\documentclass[11pt,fleqn]{article}
\usepackage[a4paper, margin=2cm, bottom=2.5cm]{geometry}

\usepackage{amsmath,amssymb,amsfonts,amsthm}
\usepackage{bbm}
\usepackage{mathtools}
\mathtoolsset{showonlyrefs}
\usepackage{enumitem}
\usepackage{hyperref}
\usepackage{graphicx}
\usepackage{float}

\usepackage[symbol]{footmisc}

\usepackage{authblk}
\usepackage{silence}
\newtheorem{theorem}{Theorem}[section]

\newtheorem{proposition}[theorem]{Proposition}
\newtheorem{corollary}[theorem]{Corollary}

\newtheorem{definition}[theorem]{Definition}

\newtheorem{remark}[theorem]{Remark}

\newtheorem{meta-theorem}[theorem]{Meta-Theorem}

\usepackage[
  style=authoryear,  % citation style: author-year
  maxbibnames=99,    % show up to 99 authors in the bibliography (all of them)
  maxcitenames=2,    % show at most 2 authors in citations before 'et al.'
  mincitenames=1,    % show 1 author before using 'et al.'
  uniquename=false,  % optional: avoid over-disambiguation
  uniquelist=false,
  sorting=none,       % or 'nyt' if you prefer alphabetical
  autocite=inline
]{biblatex}
\usepackage{xcolor}

\newcommand{\MSR}{\operatorname{MSR}}

\newcommand{\conv}{\operatorname{conv}}

\newcommand{\one}{\mathbbm{1}}

\newcommand{\op}[1]{\operatorname{#1}}
\newcommand{\CAL}[1]{\mathcal{#1}}
\newcommand{\BB}[1]{\mathbb{#1}}

\newcommand{\pare}[1]{\!\left(#1\right)}
\newcommand{\spare}[1]{\!\left[#1\right]}
\newcommand{\cpare}[1]{\!\left\{#1\right\}}
\newcommand{\ol}[1]{\overline{#1}}

\title{\textbf{On the stability of scheduling under a \\ randomly varying channel: 
insights from \\ generalised network flows and cephoids}}

\author[1]{N. Soprano-Loto}
\author[2,3,4]{U. Ayesta}
\author[2]{I.M. Verloop}

\affil[1]{Centre Inria de Paris}
\affil[2]{IRIT, Université de Toulouse, CNRS, Toulouse INP, UT3, Toulouse, France}
\affil[3]{IKERBASQUE, Basque Foundation for Science, 48011 Bilbao, Spain}
\affil[4]{UPV/EHU, Univ. of the Basque Country, 20018 Donostia, Spain}
\affil[ ]{\textit{emails:} \texttt{nahuel.soprano-loto@inria.fr}, \texttt{urtzi.ayesta@irit.fr}, \texttt{ina-maria.verloop@cnrs.fr}}

\date{\today}

\begin{document}
\maketitle

\begin{abstract}
We study the problem of scheduling a single server among $K$ queues evolving in an autonomous random environment with finitely many states, each state specifying the current channel gain of every queue. The scheduler observes the channel gains, and possibly the queue lengths, and allocates the server's time among the queues. We develop two representations of this problem, which yield complementary insights. The first is with a generalised network flow, an object studied in combinatorial optimisation. It characterises stability by the existence of a generalised flow of maximum value, and gives access to strongly polynomial algorithms both to test a given arrival-rate vector and to compute a queue-length-agnostic policy supporting it. The second is in terms of cephoids, objects from convex geometry whose machinery we exploit. Under a non-degeneracy assumption on the channel gains, the theory yields an iterative procedure describing the geometry of the stability region precisely, whence a characterisation of the region by a minimal family of load inequalities and, with it, the least server capacity able to support a prescribed arrival-rate vector. For two queues, these inequalities become explicit in the parameters of the model, and we build on them to associate with each arrival-rate vector in the stability region a supporting policy in closed form. The ON/OFF case -- the classical randomly varying connectivity model, in which each channel gain alternates between zero and a fixed positive value -- unifies the picture: there all our descriptions become explicit, and a single statement gathers them. The generalised flow moreover reduces to a classical one, so that the max-flow/min-cut theorem applies and recovers the known load inequalities independently, each appearing as a cut of the associated network.
\end{abstract}

{\small
\noindent\textit{Conference version.}
A shorter version of this paper, containing a subset of the present results, appeared in the proceedings of the IFIP Performance 2025 conference \parencite{SopranoLoto2025geometry}; the present paper extends it with additional results and full proofs.
}



\section{Introduction}
We study a fundamental object in operations research: the stability region of a single-server multi-class queueing system operating in a random environment.
Time is slotted and indexed by $t\in\BB N_0= \{0,1,2,\ldots\}$.
There are $K\in\BB N= \{1,2,\ldots\}$ queues, indexed by $\CAL K=\{1,\ldots,K\}$.
Arrivals are exogenous and determined by a rate vector $\lambda\in[0,\infty)^{K}$: for each $k\in\CAL K$, the quantity $\lambda(k)$ is the mean number of class-$k$ arrivals per slot.
The random environment is a gain process $(G_t)_{t\in\BB N_0}$ evolving autonomously -- that is, independently of the queue lengths and of the scheduling decisions -- as an irreducible discrete-time Markov chain on a finite state space $\CAL G\subseteq[0,\infty)^K$: the channel gain of queue $k$ at time $t$ is $G_t(k)$.
Write $\nu$ for the stationary distribution of $(G_t)_{t\in\BB N_0}$.

A single server dynamically allocates its capacity -- normalised to $1$ without loss of generality -- among the $K$ queues, following a policy whose decisions are based on the observation of the environment and, possibly though not necessarily, on that of the queue lengths.
Concretely, at each slot $t$ the policy selects a vector $\alpha_t$ in the set $\bigl\{\alpha\in[0,\infty)^{K}:\sum_{k\in\CAL K}\alpha(k)\le 1\bigr\}$, where $\alpha_t(k)$ is the fraction of the slot granted to queue $k$.
Under this choice, the instantaneous service rate of queue $k$ is the product $\alpha_t(k)\,G_t(k)$.
In wireless terms, $G_t(k)$ is the rate achievable by queue $k$ when granted the whole slot, and its fluctuation may be caused by fading, by the mobility of the users, or by any other mechanism acting on the channels.
We comment on the modelling assumptions in Section~\ref{section:model_definition}.

Our framework is similar to that of \textcite{shakkottai2002scheduling}, who introduced this model with applications to wireless systems in mind.
They characterise the stability region in terms of queue-length-agnostic policies, the so-called static policies.
This characterisation is non-constructive, which suffices for their purpose: proving that certain policies -- which do require observing queue lengths -- are throughput-optimal, that is, stabilise the system whenever this is possible at all.
It nevertheless leaves the following questions open.
How can one efficiently decide whether a given arrival-rate vector lies in the stability region?
How can one construct a static policy supporting it?
What is the precise geometry of the region?
The present paper addresses these three questions.

A key ingredient is the identification of the stability region with other mathematical structures.
First, we relate it to a generalised network flow, or network flow with gains: a generalisation of the classical network flow, whose foundations were laid by Ford and Fulkerson (see, e.g., \parencite{ford1962flows}).
Connections between stability of Markov processes and network flows have appeared before: two examples are the use of the max-flow/min-cut theorem to study the stability region of a queueing system with interdependent servers in \parencite{tassiulas1992stability}, and the analysis of reversible random walks via electrical networks, systematised in \parencite{DoyleSnell1984}.
We contribute to this line of work by establishing a connection between scheduling in a queueing systems in random environments and generalised network flows.
Second, we show that the stability region carries a cephoidal structure, a cephoid being a particular type of polytope studied in convex geometry, mainly by Rosenmüller and Pallaschke.
In this way, the paper bridges three areas: queueing systems, combinatorial optimisation, and convex geometry.

The identification with generalised network flows provides, on the one hand, a new characterisation of the stability region in terms of the existence of generalised network flows of maximum value.
On the other hand, it yields strongly polynomial algorithms for the first of the questions above, the \emph{feasibility problem}.
These algorithms, inherited directly from \parencite{Vegh2017,olver2020}, also return a stabilising static policy whenever one exists.

The cephoidal identification allows us to inherit a geometric description of the stability region, which turns out to be a rather special polytope.
The description is fine-grained: it identifies the Pareto faces of the region one by one, through the combinatorial objects known as reference systems.
Since each Pareto face carries one inequality, the minimal H-description of the stability region -- a description by a minimal number of affine inequalities, here the Pareto-face inequalities together with the non-negativity constraints -- follows as an immediate corollary.
As far as we are aware, a minimal description of this type was previously available, within this family of models, only in the ON/OFF case \parencite{tassiulas1993dynamic}.
For arbitrary environments, the H-description is explicit in the two-queue case, where it yields in turn an explicit rule for constructing queue-length-agnostic policies.
For general $K$, it is attained through an iterative procedure directly inherited from the convex-geometry literature, under a non-degeneracy assumption on the channel gains.
The number of Pareto faces then admits a closed combinatorial expression in the numbers of queues and of environments; perhaps counterintuitively, it does not depend on the gains themselves.
The cephoidal identification also answers a question of design.
The deGua simplices generating the region scale with the server's capacity, and so therefore does the region itself; the minimal H-description then turns this into a formula for the smallest capacity under which a prescribed arrival-rate vector can be served, and singles out the Pareto face that acts as the bottleneck.

The ON/OFF case -- in which each channel is either available at a fixed rate or not available at all -- brings the two identifications together.
There every description developed above becomes explicit, and a single theorem gathers them: lying in the stability region, being supported by a static policy, belonging to the cephoid, satisfying the load inequalities of \parencite{tassiulas1993dynamic} and admitting a flow of maximum value are all equivalent, and each condition is written out in the parameters of the model.
The flow involved is moreover classical rather than generalised, the gains being dispensable here; this gives access to the max-flow/min-cut theorem and, with it, to a proof of the characterisation of \parencite{tassiulas1993dynamic} that is independent of that reference.
The argument is of a completely different nature, and carries a further interpretation of the stability region: each of the load inequalities corresponds to a cut of the associated network, so that the region is the set of arrival-rate vectors for which every cut has enough capacity to carry the demand.

\subsection{List of contributions}
We summarise our contributions as follows.
\begin{enumerate}
    \item\label{it:generalised-flow} We identify the scheduling problem in a random environment with a generalised network flow.
    This identification allows us to
    \begin{enumerate}
        \item characterise the stability region in terms of the existence of flows of maximum value;
        \item obtain strongly polynomial algorithms to check feasibility and to construct queue-length-agnostic policies.
    \end{enumerate}
    \item\label{it:identify-cephoid} We identify a cephoidal structure in the stability region.
    This identification allows us to
    \begin{enumerate}
        \item give a detailed geometric description of the region and, in particular, its minimal H-description;
        \item determine the least server capacity under which a prescribed arrival-rate vector can be served, and the Pareto face that acts as the bottleneck;
        \item in the two-queue case, where the cephoidal representation is explicit, produce in closed form a queue-length-agnostic policy supporting any arrival-rate vector in the stability region.
    \end{enumerate}
    \item\label{it:onoff} We show that the ON/OFF case unifies the two identifications: there all the descriptions above become explicit and are gathered in a single statement.
    The flow involved is then classical, so that the max-flow/min-cut theorem yields, independently of \parencite{tassiulas1993dynamic}, the characterisation of the stability region obtained there, together with a reading of its inequalities as cuts of the associated network.
\end{enumerate}

\subsection{Bibliographic review}
\paragraph{Scheduling in an autonomous random environment.}
The seminal reference for this setting is \parencite{tassiulas1993dynamic}, which introduces the randomly varying connectivity (ON/OFF) model and characterises its stability region by an explicit family of load inequalities, stated there in strict form.
Stability in this setting is studied further in \parencite{bambos2004queueing,Bambos2005}, and in \parencite{SLAJV2025}, where the impact of the decision epochs on the stability region is analysed.
More general environments are considered in \parencite{shakkottai2002scheduling}; see also \parencite{stolyar2004,stolyar_alone,eryilmaz2005stable} for further related developments.

\paragraph{Network flows.}
We have already mentioned Ford and Fulkerson's foundational work on classical network flows -- including the max-flow/min-cut theorem -- as well as the extension to generalised network flows, or network flows with gains.
The gain factors in the generalised case allow the model to represent situations in which flow is amplified or attenuated: examples are power transmission networks, where the gains capture the fraction of energy surviving transmission along each line, and production or manufacturing networks, where they represent the yield from input to output material.
The first combinatorial treatment of generalised network flows is \parencite{first_with_gains}, which develops a maximal-flow procedure for networks with gains; a similar procedure was obtained independently in \parencite{onaga1967}.
The first polynomial-time combinatorial algorithm for computing generalised maximum flows was given in \parencite{goldberg1991}; much later, \parencite{Vegh2017} introduced the first strongly polynomial algorithm, subsequently improved in \parencite{olver2020}.

\paragraph{Cephoids.}
The recent monograph \parencite{cephoids} compiles the existing material on cephoids, gathering a series of papers by Rosenmüller co-authored mainly with Pallaschke.

\section{The basic model}
\label{section:model_definition}

\paragraph{Autonomous arrivals.}
There are $K\in\BB N$ classes, or queues, and we call $\CAL K=\{1,\ldots,K\}$ the set of classes.
For each $k\in\CAL K$, there is an i.i.d.\ sequence $A(k)=(A_t(k))_{t\in\BB N_0}$ of $\BB N_0$-valued random variables, the sequences $\{A(k):k\in\CAL K\}$ being mutually independent, and we assume that $\BB E\spare{A_t(k)}=\lambda(k)\in[0,\infty)$.
The random variable $A_t(k)$ represents the number of arrivals of tasks of class $k$ in the time slot $t$; these arrivals are \emph{autonomous}, in the sense that they are exogenous and in particular unaffected by the queue lengths and by the scheduling decisions.
We call $\lambda=\pare{\lambda(1),\ldots,\lambda(K)}\in[0,\infty)^{K}$ the \emph{arrival-rate vector}.

\paragraph{Autonomous environmental evolution.}
By \emph{environment} we mean the vector of instantaneous gains: an environment is a vector $g\in[0,\infty)^K$ whose $k$-th coordinate $g(k)$ is the \emph{gain} of queue $k$.
A gain is not itself a service rate: as specified in the queue dynamics below, the instantaneous service rate of a class is the product of its instantaneous gain and the instantaneous capacity dedicated to it.
We assume that the environment takes finitely many values, collected in the \emph{gain space} $\CAL G\subseteq[0,\infty)^{K}$, whose elements we label as
\begin{align}
    \CAL G=\cpare{g_1,\ldots,g_M},\qquad M=|\CAL G|\in\BB N,
\end{align}
the labelling being arbitrary.
The evolution of the environment is governed by the \emph{gain process} $(G_t)_{t\in\BB N_0}$, an irreducible discrete-time Markov chain with state space $\CAL G$, so that $G_t(k)$ is the gain of queue $k$ in the time slot $t$.
The chain evolves \emph{autonomously}, that is, independently of the queue lengths and of the scheduling decisions.
For simplicity, we assume that it is in equilibrium, and we denote by $\nu$ its stationary distribution; since the chain is irreducible and $\CAL G$ is finite, $\nu$ charges every environment.

It is often convenient to work with the labels rather than with the environments themselves.
Write $\CAL M=\{1,\ldots,M\}$ for the set of labels, and let $\gamma\in[0,\infty)^{M\times K}$ be the matrix whose $m$-th row is the $m$-th environment,
\begin{align}
    \gamma(m,k)=g_m(k),\qquad m\in\CAL M,\ k\in\CAL K,
\end{align}
so that $\CAL G=\cpare{\gamma(m,\cdot):m\in\CAL M}$ and the entry $\gamma(m,k)$ is the gain of queue $k$ in the $m$-th environment.
Writing $\nu(m)$ for the mass that $\nu$ gives to $g_m$ turns the stationary distribution into the row vector $\pare{\nu(1),\ldots,\nu(M)}$.
We shall pass freely between the two descriptions, using $g$, $g(k)$ and $\nu(g)$ when it is natural to speak of the environments, and $m$, $\gamma(m,k)$ and $\nu(m)$ when it is natural to speak of their labels.
The matrix $\gamma$ is determined by $\CAL G$ up to a permutation of its rows; no object introduced below depends on the labelling, though it will occasionally be convenient to fix a particular one.

\paragraph{The ON/OFF case.}
Of particular importance is the ON/OFF case, in which each class is either available at a fixed peak rate or not available at all.
It is obtained by fixing a vector $r\in(0,\infty)^{K}$ of \emph{peak rates} and letting the gain of each class be either its peak rate or zero:
\begin{align}
    \CAL G=\cpare{g\in[0,\infty)^{K}:g(k)\in\{0,r(k)\}\text{ for every }k\in\CAL K}.
\end{align}
Class $k$ is said to be ON in the environment $g$ when $g(k)=r(k)$, and OFF when $g(k)=0$.
An environment is thus determined by the set of classes that are ON, so there are $M=2^{K}$ environments.
Equivalently, and in the notation we shall use below,
\begin{align}
    \CAL G=\cpare{r\odot b:b\in\CAL B},\qquad \CAL B=\{0,1\}^{K},
\end{align}
the vector $b$ recording which classes are ON.

\begin{remark}[Hadamard product]\label{remark:hadamard_product}
    The symbol $\odot$ introduced in the previous paragraph will be used throughout the article.
    It denotes the Hadamard, or entry-wise, product of matrices, and applies to vectors by viewing them as matrices with one dimension equal to one.
\end{remark}

\begin{definition}[Policy]
    Let $\CAL Q=\BB N_0^{K}$ denote the queue-length state space: for $q\in\CAL Q$, the entry $q(k)$ is the number of waiting tasks of class $k$.
    Write
    \begin{align}
        \Delta=\Bigl\{\alpha\in[0,\infty)^{K}:\sum_{k\in\CAL K}\alpha(k)\le 1\Bigr\}
    \end{align}
    for the set of substochastic vectors on $\CAL K$.
    A \emph{(Markovian) policy} is a map
    \begin{align}
        \CAL Q\times\CAL G\ni(q,g)\longmapsto\alpha_{q,g}\in\Delta ,
    \end{align}
    assigning to each pair consisting of a queue-length vector and an environment the proportions of the server capacity dedicated to each class, the slack $1-\sum_{k\in\CAL K}\alpha_{q,g}(k)$ being the capacity left idle.
    What the server shares out is its time within the slot, which is why the instantaneous service rate of a class is proportional to the share it receives: in state $(q,g)$, class $k$ is served at rate $\alpha_{q,g}(k)\,g(k)$, as made precise in the queue dynamics below.
    The capacity is normalised to $1$ without loss of generality, by the scaling observed in Section~\ref{section:dimensioning}.
\end{definition}

\begin{definition}[Static policies]
    A policy is said to be \emph{static} (or agnostic to the queue lengths) if it depends only on the environment and not on the queue lengths.
    More precisely, $\alpha$ is a static policy if $\alpha_{q,g}=\alpha_{q',g}$ for all $g\in\CAL G$ and $q,q'\in\CAL Q$.
\end{definition}

A static policy can be identified with a \emph{substochastic matrix} $\phi$ of dimension $M\times K$, that is, a matrix with non-negative entries whose rows sum to at most one.
Passing to the labels, a static policy $\alpha$ corresponds to the matrix whose rows are $\phi(m,\cdot)=\alpha_{q,g_m}$, $m\in\CAL M$, which by the above do not depend on the choice of $q\in\CAL Q$.

\begin{remark}
    In \parencite{shakkottai2002scheduling}, static policies are randomised rather than fractional: in the $m$-th environment, the whole capacity is dedicated to class $k$ with probability $\phi(m,k)$, the server idling with the remaining probability $1-\sum_{k\in\CAL K}\phi(m,k)$.
    The two formulations are equivalent from the stability standpoint, since by ergodicity they yield the same long-run average service rates; they differ in the fluctuations of the service process, but not in the stability region.
\end{remark}

\paragraph{Queue dynamics.}
We now construct the queue-length process $(Q_t)_{t\in\BB N_0}$, which takes values in $\CAL Q$.
Besides the gain process $(G_t)_{t\in\BB N_0}$, the construction rests on two further primitives, the three being mutually independent.
The first is the aforementioned arrival process $A=(A_t)_{t\in\BB N_0}$.
The second is, for each $k\in\CAL K$, an i.i.d.\ process $U(k)=(U_t(k))_{t\in\BB N_0}$ with common distribution $\CAL U(0,1)$, the processes $\{U(k):k\in\CAL K\}$ being mutually independent.
These drive the departures through a family of measurable maps $h_\mu:(0,1)\to\BB N_0$, indexed by $\mu\ge 0$ and normalised so that
\begin{align}
    \int_{0}^1 h_{\mu}(x)\,\mathrm dx=\mu .
\end{align}
The role of $h_\mu$ is that of the generalised inverse used to simulate a random variable from a uniform one: if $F$ is the cumulative distribution function of an $\BB N_0$-valued random variable, then $x\mapsto\inf\cpare{n\in\BB N_0:F(n)\ge x}$ maps a uniform variable on $(0,1)$ to a variable with law $F$.
Thus $h_\mu$ encodes the law of the number of departures when the rate granted is $\mu$, and the normalisation says precisely that this number has mean $\mu$.
Apart from the normalisation, the family $(h_\mu)_{\mu\ge 0}$ may be chosen freely.

The queue lengths are then defined recursively.
Let $Q_0$ be arbitrary and assume that $Q_t$ has been defined.
Set
\begin{align}
    \mu_t(k)=\alpha_{Q_t,G_t}(k)\,G_t(k),\qquad k\in\CAL K,
\end{align}
the rate granted to class $k$ at time $t$ by the policy $\alpha$, and let $h_{\mu_t(k)}\pare{U_t(k)}$ be the corresponding number of departures.
The evolution is governed by the Lindley recursion
\begin{align}\label{equation:queue_evolution}
    Q_{t+1}(k)=\spare{Q_t(k)+A_t(k)-h_{\mu_t(k)}\pare{U_t(k)}}^+, \quad k\in\CAL K.
\end{align}
In words, queue $k$ at time $t+1$ is obtained from its previous content $Q_t(k)$ by adding the arrivals $A_t(k)$, subtracting the intended departures $h_{\mu_t(k)}\pare{U_t(k)}$ and truncating at zero to preclude negative queue lengths.
Since $U_t$ is independent of $(Q_t,G_t)$, the normalisation of $h_\mu$ yields
\begin{align}
    \BB E\spare{h_{\mu_t(k)}\pare{U_t(k)}\;\middle|\;Q_t=q,G_t=g}=\alpha_{q,g}(k)\,g(k),
\end{align}
so that the conditional expected number of intended services -- that is, before the non-negativity truncation -- is exactly the rate $\mu_t(k)$ allocated to class $k$.
By construction, under a Markovian policy, the pair $((Q_t,G_t))_{t\in\BB N_0}$ is a Markov chain on $\CAL Q\times\CAL G$.

It is instructive to specialise the last identity to a static policy $\phi$, in which case the conditional expectation does not depend on the queue lengths: in the $m$-th environment, class $k$ receives $\phi(m,k)\,\gamma(m,k)$ intended services on average.
Averaging over the stationary distribution of the gain process, the mean number of intended class-$k$ services per slot in equilibrium is therefore
\begin{align}\label{equation:mean_service_static}
    \sum_{m\in\CAL M}\nu(m)\,\phi(m,k)\,\gamma(m,k)=\pare{\nu(\phi\odot\gamma)}(k),
\end{align}
the $k$-th entry of the row vector $\nu(\phi\odot\gamma)$.
This vector of mean service rates is the quantity through which static policies enter the characterisation of the stability region in Theorem~\ref{theorem:shakkottai}.

\begin{remark}[Population and timescales]\label{remark:population_timescales}
    In our model the number of queues $K$ is fixed.
    In many classical settings this requires no justification: the queues index a structurally given set of job classes or stations, as in closed queueing networks, whose population is constant by construction.
    In wireless contexts, by contrast, the queues correspond to users, who do come and go, and the assumption becomes one of timescale.
    It is legitimate when the environment fluctuates fast compared with the arrivals and departures of users, so that the latter may be treated as frozen over the horizon on which the scheduler acts.
    Models in which this separation fails, and the population must itself be treated as dynamic, form a literature of their own; see \parencite{sankararaman2017} for one such framework, based on spatial birth-and-death dynamics.
\end{remark}

\begin{remark}[On the environment]\label{remark:environment_modelling}
    The model prescribes how the environment evolves, but says nothing about the mechanism responsible for its fluctuation.
    In wireless terms, the variation of the gains may be caused by fading, whether slow or fast, the slot playing the role of the coherence time.
    The formulation is not tied to fading, however: any mechanism making the gains fluctuate over time is covered just as well, the mobility of the users being a natural example, and the $K$ gains may be correlated in an arbitrary way.

    The finiteness of $\CAL G$, on the other hand, is an approximation, the gains of a physical channel varying continuously.
    It is a mild one, in that neither the cardinality $M$ nor the gains themselves are subject to any restriction: any finite set of gain vectors, under any stationary law, is covered by the results below.
    Genuinely continuous environments fall outside the present framework; we return to them in Section~\ref{remark:radial_expectation}.
\end{remark}

\section{Stability notions}

In the following definitions, we keep $\nu$ and $\gamma$ fixed, so we omit them from the notation unless we want to make the dependence on them explicit.

\begin{definition}[Stability]
    For a fixed arrival-rate vector $\lambda$ and a fixed policy $\alpha$, the process $((Q_t,G_t))_{t\in\BB N_0}$ is a Markov chain with countable state space $\CAL Q\times\CAL G$, so that the standard definitions for Markov chains apply.
    We say that this process is \emph{stable} if it is positive recurrent.
\end{definition}

\begin{definition}[Stability region of a policy]
    The stability region associated with a policy $\alpha$ is the set of arrival-rate vectors that it stabilises:
    \begin{align}
        \CAL R_{\alpha}=\cpare{\lambda\in[0,\infty)^{K}:\text{the Markov chain associated with $\lambda$ and $\alpha$ is stable}}.
    \end{align}
\end{definition}

\begin{definition}[Maximum stability region and feasibility]
    For fixed $\nu$ and $\gamma$, the \emph{maximum stability region} is the union of the stability regions of all policies:
    \begin{align}\label{equation:MSR_definition}
        \MSR_{\nu,\gamma}=\bigcup_{\alpha\textnormal{ policy}}\CAL R_\alpha .
    \end{align}
    In words, an arrival-rate vector belongs to $\MSR_{\nu,\gamma}$ if it can be stabilised by some policy, in which case it is called \emph{stabilisable}.
    Our main object of study is
    \begin{align}
        \CAL S_{\nu,\gamma}=\ol{\MSR_{\nu,\gamma}},
    \end{align}
    the overline denoting topological closure, and we say that $\lambda$ is \emph{feasible} if $\lambda\in\CAL S_{\nu,\gamma}$.
    We shall refer to $\CAL S_{\nu,\gamma}$ simply as the \emph{stability region}, the sets $\CAL R_\alpha$ and $\MSR_{\nu,\gamma}$ being always named in full.
\end{definition}

\begin{remark}[Closure and vocabulary]\label{remark:closure}
    Passing to the closure is not a matter of convenience: the geometry we are after is that of a polytope (Theorem~\ref{theorem:cephoid_identification}), and faces, normals and supporting hyperplanes have no counterpart for $\MSR_{\nu,\gamma}$, which need not be closed.
    Little is lost by it: feasibility and stabilisability differ at most along the boundary, where stability depends on finer features of the arrival and gain processes than the rates alone.
    The two names reflect the two viewpoints that the paper brings together: \emph{stabilisable} is the term of queueing theory, \emph{feasible} that of the optimisation side of the correspondences we establish.
\end{remark}

The following result appears in \parencite{shakkottai2002scheduling}.

\begin{theorem}[\texorpdfstring{\cite[Theorem 3.1]{shakkottai2002scheduling}}{Shakkottai and Stolyar, 2002}]
\label{theorem:shakkottai}
The following characterisation of $\CAL S_{\nu,\gamma}$ holds:
\begin{align}\label{equation:equivalence_shakkotai_1}
    \CAL S_{\nu,\gamma}
    =\overline{\bigcup_{\phi \textnormal{ static}}\CAL R_\phi}
    =\bigcup_{\phi \textnormal{ substochastic}}
    \cpare{\lambda\in[0,\infty)^{K}:\lambda\le \nu(\phi\odot \gamma)}.
\end{align}
\end{theorem}

In the first union, $\phi$ is to be understood as a static policy, in the second as a matrix.
The inequality on the right-hand side of \eqref{equation:equivalence_shakkotai_1} is coordinatewise, so that $\lambda\in\CAL S_{\nu,\gamma}$ if and only if there is a substochastic matrix $\phi$ with
\begin{align}
    \lambda(k)\le \sum_{m\in\CAL M}\nu(m)\,\phi(m,k)\,\gamma(m,k),\qquad k\in\CAL K,
\end{align}
the right-hand side being the mean service rate offered to class $k$ computed in \eqref{equation:mean_service_static}.
The condition becomes more transparent when written in terms of the policy rather than of the matrix.
By definition, a static policy does not depend on the queue lengths: the vector $\alpha_{q,g}$ is the same for every $q\in\CAL Q$, and we write $\alpha_g$ for this common value, so that the policy is a map $g\mapsto\alpha_g$ on $\CAL G$ alone.
With $G$ a random environment of law $\nu$, the condition then reads
\begin{align}\label{equation:drift_condition_alpha}
    \lambda(k)\le \BB E\spare{\alpha_{G}(k)\,G(k)},\qquad k\in\CAL K,
\end{align}
a per-class drift condition: the arrival rate of each class must not exceed the mean rate at which the policy serves it.
For completeness, a proof of Theorem~\ref{theorem:shakkottai} adapted to our notation is given in Appendix~\ref{appendix:proof_characterisation}.

\begin{remark}[Dependence on the law of the environment]\label{remark:nu_only}
    Theorem~\ref{theorem:shakkottai} involves the gain process only through its stationary distribution $\nu$.
    The temporal structure of the environment is therefore immaterial for stability: an i.i.d.\ sequence of gain vectors and a strongly correlated chain with the same stationary law have the same stability region.
    Delay is another matter, and does depend on that structure.
    So does stability itself, once the scheduler is no longer free to act at every slot: \parencite{SLAJV2025} shows that the maximum stability region depends on the epochs at which the scheduling decisions are taken.

    The same observation suggests a natural generalisation.
    We believe that the extension to a merely stationary and ergodic $(G_t)_{t\in\BB N_0}$, with $\CAL G$ still finite, could be carried out at a moderate cost; the main adjustment is that the pair $((Q_t,G_t))_{t\in\BB N_0}$ is then no longer a Markov chain, so that positive recurrence is unavailable as a notion of stability and has to be replaced by one suited to a non-Markovian setting.
    We do not pursue this here.
\end{remark}

\begin{remark}
In \parencite{shakkottai2002scheduling,stolyar2004}, static policies serve as a theoretical device: the first identity in Theorem~\ref{theorem:shakkottai} says that the stability region is the closure of what static policies alone achieve, and this is what allows the authors to establish the \emph{throughput-optimality} of policies such as max-weight or the exponential rule, that is, their ability to stabilise every stabilisable arrival-rate vector.
Two families of policies are thus at play, and they are dual in their informational requirements: the \emph{queue-aware} policies just mentioned track the backlog and need no knowledge of $\lambda$, whereas a static policy needs $\lambda$, $\nu$ and $\gamma$ at the design stage but ignores the backlog once deployed.

Static policies are therefore not merely a theoretical tool.
They are the natural object in architectures where the backlog is invisible to the scheduler, as in certain uplink designs in which the queues sit at the transmitters and the channel is the only state observed.
In such a setting, the dependence on $\lambda$ is unavoidable since, except in degenerate cases, no single static policy satisfies \eqref{equation:drift_condition_alpha} for every feasible arrival-rate vector: the policy must be chosen as a function of the arrival-rate vector it is meant to support.
This design problem is a central concern of the present paper; see Section~\ref{section:feasibility}.
\end{remark}

\section{Feasibility through generalised network flows}
\label{section:feasibility}

In this section we address the question of deciding, given $\nu$ and $\gamma$, whether a given arrival-rate vector $\lambda$ is feasible.
By Theorem~\ref{theorem:shakkottai}, this is the case if and only if the linear system in the unknowns $\pare{\phi(m,k)}_{m\in\CAL M,\,k\in\CAL K}$,
\begin{align}\label{equation:feasibility_system}
    \phi(m,k)\ge 0,\qquad
    \sum_{k\in\CAL K}\phi(m,k)\le 1,\qquad
    \sum_{m\in\CAL M}\nu(m)\,\gamma(m,k)\,\phi(m,k)\ge\lambda(k),
\end{align}
admits a solution.
The first two groups of constraints say that $\phi$ is a static policy; the third, that the mean service rate it offers covers the arrival rate of every class.
A solution is thus a static policy meeting this requirement, and we call it a \emph{feasible static policy} for $\lambda$.
This is a linear feasibility problem and can therefore be settled by linear programming.
Doing so, however, treats the problem as a generic one and ignores its structure; in particular, the running time of the general-purpose methods depends on the numerical values of the data, and not on $K$ and $M$ alone.
Exploiting that structure, we show that the problem can be solved by algorithms carrying a guarantee that generic linear programming does not offer: they are strongly polynomial, in the sense made precise below.

The system \eqref{equation:feasibility_system} is the form taken by feasibility in general, and it is existential: it asks for a policy rather than testing $\lambda$ directly.
Two specialisations are considerably more explicit.
For $K=2$, feasibility reduces to $M$ load inequalities written in the parameters of the model (Proposition~\ref{proposition:2d-H-description}), and in the ON/OFF case to one inequality per subset of classes (Theorem~\ref{theorem:onoff-characterisation}), where feasibility is also set side by side with the other descriptions obtained in this paper.

\begin{remark}
    From a network-design perspective, the feasibility problem is relevant because it determines whether a prescribed set of demands can be served at all.
    In practice these demands act as guarantees -- each user equipment must be served at a given rate -- and meeting them all simultaneously amounts to the feasibility of the corresponding rate vector $\lambda$.
    A companion design question is how much capacity the system needs in order to meet them; we return to it in Section~\ref{section:dimensioning}, once the geometry of $\CAL S_{\nu,\gamma}$ has been described.
\end{remark}

\subsection{Generalised network flows identification}
\label{section:generalised_network_flows}

Here we establish a link between the stability of our queueing model and generalised network flows.
The main result, Theorem~\ref{theorem:GNF_characterisation}, identifies the feasibility of an arrival-rate vector $\lambda$ with the existence, in a network built from $\nu$, $\gamma$ and $\lambda$, of an \emph{admissible flow} of maximum value.
We begin with the formal definitions.

\begin{definition}[Generalised network flow]\label{definition:GNF}
A \emph{generalised network flow}, or network flow with gains, is a tuple $(\CAL N,\CAL A,s,t,c,\eta)$ defined as follows:
\begin{itemize}
    \item $(\CAL N,\CAL A)$ is a finite directed simple graph, with node set $\CAL N$ and arc set $\CAL A$.
    By simple, we mean that no self-loops or multiple arcs are allowed.
    \item $s,t\in\CAL N$ are two distinct distinguished nodes, $s$ called the \emph{source} and $t$ the \emph{sink}.
    \item $c:\CAL A\to[0,\infty]$ is the \emph{capacity function}.
    \item $\eta:\CAL A\to[0,\infty)$ is the \emph{gain function}.
\end{itemize}
A \emph{flow} is simply a function $f:\CAL A\to[0,\infty)$.
We say that a flow is \emph{admissible} if it satisfies the following conditions:
\begin{itemize}
    \item $f(a)\le c(a)$ for every $a\in\CAL A$ (capacity constraints);
    \item for every node $n\in\CAL N\setminus\{s,t\}$,
    \begin{align}\label{equation:flow_balance_GNF}
        \sum_{n'\in\CAL N:(n',n)\in\CAL A}\eta(n',n)f(n',n)\ge
        \sum_{n'\in\CAL N:(n,n')\in\CAL A}f(n,n')
    \end{align}
    (generalised node-balance constraints).
    The left- and right-hand sides are called, respectively, the incoming and outgoing flow at $n$.
\end{itemize}
In words, an admissible flow respects the capacity constraints given by $c$ and is such that, at every node other than the source and the sink, the incoming flow -- weighted by the gains -- is at least the outgoing flow.
The value of a flow $f$ is defined as
\begin{align}
    |f|=\sum_{n\in\CAL N:(n,t)\in\CAL A}\eta(n,t)f(n,t).
\end{align}
\end{definition}

The classical notions of network flow and admissible flow, as in \parencite{ford1962flows}, correspond to the particular case $\eta\equiv 1$.

We now define a particular generalised network flow tailored to our queueing-system setting.

\begin{definition}[\texorpdfstring{$\op{GNF}_{\nu,\gamma,\lambda}$}{GNF (nu, gamma, lambda)}]\label{definition:GNF_nu_gamma_lambda}
    We define the generalised network flow $\op{GNF}_{\nu,\gamma,\lambda}$ as follows.
    The directed graph is
    \begin{align}
        &\CAL N= \{s\} \sqcup \CAL M \sqcup \CAL K \sqcup \{t\},
        \\
        &\CAL A = \{(s,m) : m \in \CAL M\} \cup \{(m,k) : m \in \CAL M,\, k \in \CAL K\} \cup \{(k,t) : k \in \CAL K\},
    \end{align}
    the unions in $\CAL N$ being disjoint: the source $s$ and the sink $t$ are auxiliary nodes, and each environment index $m\in\CAL M$ and each class $k\in\CAL K$ contributes a node of its own, so that no node is shared even though the two index sets overlap as sets of integers.
    % \vspace{-25pt}
    \begin{figure}[H]
    \centering
    \includegraphics[width=0.7\textwidth]{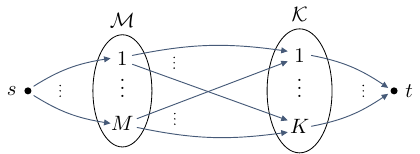}
    \caption{Directed graph associated with $\op{GNF}_{\nu,\gamma,\lambda}$.}
    \label{fig:flow-network}
\end{figure}
The capacities are
\begin{align}
&c(s,m) = \nu(m), \quad m \in \CAL M, \\
&c(m,k) = +\infty, \quad m \in \CAL M,\, k \in \CAL K, \\
&c(k,t) = \lambda(k), \quad k \in \CAL K.
\end{align}
The source and sink arcs carry unit gains, $\eta(s,m)=\eta(k,t)=1$, whereas the intermediate arc $(m,k)$ carries the gain of class $k$ in the $m$-th environment,
\begin{align}\label{equation:arc_gains}
    \eta(m,k)=\gamma(m,k),\qquad m\in\CAL M,\ k\in\CAL K.
\end{align}
The gain matrix of the environment becomes the gain function of the intermediate layer of arcs.
\end{definition}

The link between the network $\op{GNF}_{\nu,\gamma,\lambda}$ and the scheduling problem is established in the following characterisation of feasibility.
Note that the sink arcs carry unit gains, so that $|f|=\sum_{k\in\CAL K}f(k,t)$, which the capacity constraints bound by $\sum_{k\in\CAL K}\lambda(k)$.
A flow attaining this bound is therefore one of maximum value, and is precisely one saturating every sink arc.

\begin{theorem}[Characterisation via generalised network flows]\label{theorem:GNF_characterisation}
    For $\nu$, $\gamma$ and $\lambda$ as in Section~\ref{section:model_definition}, the following conditions are equivalent:
    \begin{enumerate}[label=\textit{(\roman*)}, ref=\textit{(\roman*)}]
        \item $\lambda\in \CAL S_{\nu,\gamma}$;
        \item $\op{GNF}_{\nu,\gamma,\lambda}$ admits an admissible flow $f$ of maximum value, that is, with $|f|=\sum_{k\in\CAL K}\lambda(k)$.
    \end{enumerate}
    Moreover, the proof provides explicit maps in both directions: one sending a feasible static policy for $\lambda$ to an admissible flow of maximum value, and one sending such a flow to a feasible static policy, the latter being a left inverse of the former.
\end{theorem}

\begin{proof}
    Assume $\lambda\in\CAL S_{\nu,\gamma}$.
    By Theorem~\ref{theorem:shakkottai}, there exists a substochastic matrix $\phi$ solving \eqref{equation:feasibility_system}.
    Define
    \begin{align}
        &f(k,t)=\lambda(k), \quad k\in\CAL K,
        \\
        &f(s,m)=\nu(m), \quad m\in\CAL M,
        \\
        &f(m,k)=\phi(m,k)\,\nu(m), \quad m\in\CAL M,\ k\in\CAL K.
    \end{align}
    The capacity constraints hold with equality on the source and the sink arcs, and trivially on the intermediate ones.
    At the node $m$, the outgoing flow $\sum_{k\in\CAL K}f(m,k)=\nu(m)\sum_{k\in\CAL K}\phi(m,k)$ is at most the incoming flow $f(s,m)=\nu(m)$, because $\phi$ is substochastic.
    At the node $k$, the incoming flow $\sum_{m\in\CAL M}\gamma(m,k)f(m,k)=\sum_{m\in\CAL M}\nu(m)\,\gamma(m,k)\,\phi(m,k)$ is at least the outgoing flow $f(k,t)=\lambda(k)$, by the third family of constraints in \eqref{equation:feasibility_system}.
    Hence $f$ is admissible, and its value $\sum_{k\in\CAL K}\lambda(k)$ is maximum.

    Conversely, suppose that an admissible flow $f$ of maximum value exists.
    Maximality forces $f(k,t)=\lambda(k)$ for every $k\in\CAL K$, since $|f|=\sum_{k\in\CAL K}f(k,t)$ while $f(k,t)\le\lambda(k)$.
    Define
    \begin{align}\label{equation:phi_as_a_function_of_f}
        \phi(m,k)=
        \begin{cases}
            \dfrac{f(m,k)}{f(s,m)} & \text{if }f(s,m)>0,
            \\[6pt]
            0 & \text{if }f(s,m)=0,
        \end{cases}
        \qquad m\in\CAL M,\ k\in\CAL K.
    \end{align}
    The node-balance constraint at $m$ reads $\sum_{k\in\CAL K}f(m,k)\le f(s,m)$, which shows both that $\phi$ is substochastic and that $f(m,\cdot)$ vanishes whenever $f(s,m)=0$, so that nothing is lost in the second case of \eqref{equation:phi_as_a_function_of_f}.
    Since $f(s,m)\le c(s,m)=\nu(m)$, the node-balance constraint at $k$ then yields
    \begin{align}
        \sum_{m\in\CAL M}\nu(m)\,\gamma(m,k)\,\phi(m,k)
        \ge\sum_{m\in\CAL M}\gamma(m,k)\,f(m,k)
        \ge f(k,t)=\lambda(k),
    \end{align}
    that is, $\lambda\le\nu(\phi\odot\gamma)$.
    Hence $\lambda\in\CAL S_{\nu,\gamma}$ by Theorem~\ref{theorem:shakkottai}.

    Finally, the two constructions compose as announced: on the flow built in the first part of the proof we have $f(s,m)=\nu(m)>0$, so that \eqref{equation:phi_as_a_function_of_f} returns $\phi$ itself.
\end{proof}

Theorem~\ref{theorem:GNF_characterisation} has a corollary -- Corollary~\ref{corollary:strongly_polynomial} below -- regarding the algorithmic complexity of the feasibility problem.
The corollary relies on the strongly polynomial algorithm for generalised flow maximisation first obtained in \parencite{Vegh2017} and subsequently simplified and accelerated in \parencite{olver2020}.
To state the result, we first recall the notion of strongly polynomial algorithm, in the form used in \parencite{Vegh2017}.
\begin{definition}
    An algorithm whose input consists of rational numbers is said to be \emph{strongly polynomial} if it satisfies the following three conditions:
    \emph{(i)} it uses only elementary arithmetic operations -- addition, subtraction, multiplication, division -- and comparisons;
    \emph{(ii)} the number of such operations is bounded by a polynomial in the number of input numbers, and in particular is independent of the numerical values appearing in the input;
    \emph{(iii)} every number arising during the computation has encoding length bounded by a polynomial in the total encoding length of the input, the encoding length of a rational number being the number of binary digits required to write down its numerator and denominator.
\end{definition}

Condition \emph{(ii)} is the substantive one for us, so it is worth recording what the input of our problem is.
An instance is specified by one number per arc of $\op{GNF}_{\nu,\gamma,\lambda}$: the capacity $\nu(m)$ of each source arc, the gain $\gamma(m,k)$ of each intermediate arc, and the capacity $\lambda(k)$ of each sink arc.
The input therefore consists of $K+M+KM$ numbers, and a strongly polynomial algorithm is one in which the number of operations performed is bounded in terms of $K$ and $M$ alone, with no dependence on the stationary distribution, the gains or the arrival rates themselves.

\begin{corollary}\label{corollary:strongly_polynomial}
    If $\nu$, $\gamma$ and $\lambda$ have rational entries, then there exists a strongly polynomial algorithm that decides the feasibility of $\lambda$ and, when feasible, returns a feasible static policy.
\end{corollary}

\begin{proof}
The algorithms of \parencite{Vegh2017} and \parencite{olver2020} are stated for the generalised flow maximisation problem on a directed network with a designated sink $t$ and no source, every node other than $t$ being subject to the node-balance constraint; this is the standard formulation $(P_u)$ of \cite[Section~2]{Vegh2017}.
The network $\op{GNF}_{\nu,\gamma,\lambda}$ associated with our problem includes a source $s$, and therefore does not directly fit this framework.
Appendix~\ref{appendix:adaptation_GNF} provides a simple equivalent reformulation that eliminates the source, yielding an instance to which those algorithms apply verbatim (see \cite[Theorem~2.1]{Vegh2017}).
One preliminary adjustment is needed, since that formulation requires strictly positive gains and capacities whereas $\gamma(m,k)$ and $\lambda(k)$ may vanish: the intermediate arcs with $\gamma(m,k)=0$ and the sink arcs with $\lambda(k)=0$ are deleted beforehand.
The maximum value is unchanged, an arc of zero gain delivering nothing at its endpoint and one of zero capacity carrying no flow.
The policy recovered below is completed by setting $\phi(m,k)=0$ on the deleted intermediate arcs, which does not change $\nu(\phi\odot\gamma)$, and the deleted sink arcs are saturated trivially.
Running either algorithm on this instance returns a maximum flow $f$ in strongly polynomial time.
By Theorem~\ref{theorem:GNF_characterisation}, $\lambda$ is feasible if and only if this flow saturates every arc $(k,t)$, $k\in\CAL K$, which is checked in $O(K)$ comparisons; and when it does, the same theorem yields a feasible static policy through the transformation \eqref{equation:phi_as_a_function_of_f}, which requires $O(KM)$ arithmetic operations.
The whole procedure is therefore strongly polynomial.
\end{proof}

\begin{remark}[The case \texorpdfstring{$K=2$}{K=2}]\label{remark:K2_no_need_for_flows}
    For $K=2$, the machinery of Corollary~\ref{corollary:strongly_polynomial} is not needed: both deciding feasibility and constructing a policy are settled in closed form by the geometric description obtained in Section~\ref{section:two-dimensional-case}.
    Indeed, Proposition~\ref{proposition:2d-H-description} characterises $\CAL S_{\nu,\gamma}$ by $M$ explicit load inequalities, one per environment, so that the feasibility of a given arrival-rate vector is decided by evaluating $M$ inner products, in $O(M)$ arithmetic operations and without any iteration.
    Once feasibility is established, Proposition~\ref{proposition:2d_explicit_policy} associates with the vector a static policy supporting it, given in closed form, obtained by sorting the environments and reading off a single threshold, at a cost of $O(M\log M)$.
\end{remark}

\begin{remark}
    The existence of a strongly polynomial algorithm for general linear programming is a long-standing open problem (see \parencite{Vegh2017}).
    Such a guarantee is therefore not available for the feasibility problem without the additional combinatorial structure revealed in Theorem~\ref{theorem:GNF_characterisation}.
\end{remark}

\section{Cephoidal representation of the stability region}
\label{section:cephoidal_representation}

In this section we show that $\CAL S_{\nu,\gamma}$ is a cephoid, a structure studied mainly by Rosenmüller and Pallaschke in the context of convex geometry.
We begin by recalling the definition of a cephoid, which requires the notions of Minkowski sum and deGua simplex.
We then state our identification result, Theorem~\ref{theorem:cephoid_identification}.

\begin{definition}[Minkowski sum]
	The \emph{Minkowski sum} of two subsets $A,B\subseteq\BB R^K$ is
	\begin{align}
		A+B=\{x+y:x\in A,\ y\in B\}.
	\end{align}
	This operation is associative and commutative, hence its definition extends to the sum of a finite number of subsets.
\end{definition}

\begin{definition}[deGua simplex]
	Given a vector $v\in[0,\infty)^{K}$, the associated \emph{deGua simplex} is
	\begin{align}
		\Gamma_v=\conv\{0,v(1)e_1,\ldots,v(K)e_K\},
	\end{align}
	where $\{e_1,\ldots,e_K\}$ is the canonical basis of $\BB R^K$ and $\conv$ stands for the convex hull.
\end{definition}

\begin{remark}\label{remark:characterisation_deGua}
The deGua simplex admits the following description, which is the form in which we shall use it: for every $\lambda\in[0,\infty)^{K}$,
\begin{align}\label{equation:deGua_characterisation}
    \lambda\in\Gamma_v
    \quad\Longleftrightarrow\quad
    \lambda\le v\odot \sigma\ \text{ for some substochastic }\sigma\in[0,\infty)^{K} .
\end{align}
Indeed, a point of $\Gamma_v=\conv\cpare{0,v(1)e_1,\ldots,v(K)e_K}$ is a convex combination $c_0\cdot 0+\sum_{k\in\CAL K}c_k\,v(k)e_k$, whose coefficients form a stochastic vector of dimension $K+1$; discarding the coefficient $c_0$ attached to the origin, the remaining ones form an arbitrary substochastic vector of dimension $K$, so that
\begin{align}\label{equation:deGua_equality}
    \Gamma_v=\cpare{v\odot \sigma:\ \sigma\in[0,\infty)^{K}\text{ substochastic}} .
\end{align}
This settles the case of equality.
For the inequality, note that $\Gamma_v$ is closed under coordinatewise decrease within the non-negative orthant: given $0\le\lambda\le v\odot \sigma$, set $\sigma'(k)=\lambda(k)/v(k)$ if $v(k)>0$ and $\sigma'(k)=0$ otherwise -- the latter case forcing $\lambda(k)=0$.
Then $\sigma'\le \sigma$, so that $\sigma'$ is again substochastic, and $\lambda=v\odot \sigma'$.
\end{remark}

With Minkowski sums and deGua simplices in hand, the notion of cephoid is easily defined.

\begin{definition}[Cephoid]\label{definition:cephoid}
    A \emph{cephoid} is the Minkowski sum of finitely many deGua simplices.
    In other words, the cephoids are exactly the sets of the form
    \begin{align}
        \sum_{m\in\CAL M}\Gamma_{u_m},
    \end{align}
    where $\CAL M$ is a finite index set and $u_m\in[0,\infty)^{K}$ for every $m\in\CAL M$.
\end{definition}

The choice of the letter $\CAL M$ in the previous definition is not arbitrary: in the cephoidal representation of $\CAL S_{\nu,\gamma}$, it will be the index set of the environments.

\begin{remark}\label{remark:cephoid_substochastic_vectors}
The characterisation of deGua simplices given in Remark~\ref{remark:characterisation_deGua} yields the following one for cephoids: $\lambda\in\sum_{m\in\CAL M}\Gamma_{u_m}$ if and only if there exist $K$-dimensional substochastic vectors $(\sigma_m)_{m\in\CAL M}$ such that
\begin{align}\label{equation:decomposition_sub-stochastic}
    \lambda\le \sum_{m\in\CAL M}u_m\odot \sigma_m.
\end{align}
Indeed, by \eqref{equation:deGua_equality}, the Minkowski sum $\sum_{m\in\CAL M}\Gamma_{u_m}$ consists exactly of the vectors $\sum_{m\in\CAL M}u_m\odot\sigma_m$ with $(\sigma_m)_{m\in\CAL M}$ substochastic, which settles the case of equality; for the inequality, a vector $\lambda$ with $0\le\lambda\le\sum_{m\in\CAL M}u_m\odot\sigma_m$ can be split coordinate by coordinate as $\lambda=\sum_{m\in\CAL M}\lambda_m$ with $0\le\lambda_m\le u_m\odot\sigma_m$, and Remark~\ref{remark:characterisation_deGua} applies to each addend.
In particular, a cephoid is closed under coordinatewise decrease within the non-negative orthant.
\end{remark}

\begin{theorem}[Cephoidal representation of the stability region]\label{theorem:cephoid_identification}
For the queueing system introduced in Section~\ref{section:model_definition}, the stability region admits the following cephoidal representation:
\begin{align}\label{equation:MSR_as_cephoid}
    \CAL S_{\nu,\gamma}=\sum_{m\in\CAL M}\Gamma_{\nu(m)\gamma(m,\cdot)}.
\end{align}
\end{theorem}

\begin{proof}
    Set $u_m=\nu(m)\gamma(m,\cdot)$ for every $m\in\CAL M$.
    We have seen that $\lambda$ belongs to the right-hand side of \eqref{equation:MSR_as_cephoid} if and only if inequality \eqref{equation:decomposition_sub-stochastic} holds for some family of substochastic vectors $(\sigma_m)_{m\in\CAL M}$.
    Under the identification $\phi(m,\cdot)=\sigma_m$ for $m\in\CAL M$, inequality \eqref{equation:decomposition_sub-stochastic} is a restatement of the inequalities appearing in \eqref{equation:equivalence_shakkotai_1}, and the result follows by Theorem~\ref{theorem:shakkottai}.
\end{proof}

\begin{remark}
    The description of a stability region as a Minkowski sum is not new in itself; see for instance \cite[Equation~(3)]{NMR2003}.
    What is specific to \eqref{equation:MSR_as_cephoid} is that every summand is a deGua simplex, so that the sum is a cephoid and the machinery developed for cephoids becomes available.
\end{remark}

The cephoidal representation yields at once a family of conditions necessary for feasibility.
Let $\lambda\in\CAL S_{\nu,\gamma}$ and $w\in[0,\infty)^{K}$.
By \eqref{equation:MSR_as_cephoid} and Remark~\ref{remark:cephoid_substochastic_vectors}, there are substochastic vectors $\pare{\sigma_m}_{m\in\CAL M}$ with $\lambda\le\sum_{m\in\CAL M}\nu(m)\,\gamma(m,\cdot)\odot\sigma_m$, and the non-negativity of the entries of $w$ gives
\begin{align}
    \langle\lambda,w\rangle
    &\le\Bigl\langle\sum_{m\in\CAL M}\nu(m)\,\gamma(m,\cdot)\odot \sigma_m,\ w\Bigr\rangle
    \\
    &=\sum_{m\in\CAL M}\nu(m)\sum_{k\in\CAL K}\gamma(m,k)\,\sigma_m(k)\,w(k)
    \\
    &\le\sum_{m\in\CAL M}\nu(m)\max_{k\in\CAL K}\gamma(m,k)\,w(k),
\end{align}
the last inequality holding because, for each $m$, the entries of $\sigma_m$ are non-negative and sum to at most one.
These necessary conditions turn out to be sufficient as well, so that they describe $\CAL S_{\nu,\gamma}$ completely.
The proof of the statement below rests on Theorem~\ref{theorem:shakkottai} together with a duality argument, and yields both implications at once; we defer it to Appendix~\ref{appendix:proof_dual_description}.

\begin{proposition}[Dual description of the stability region]\label{proposition:dual_description}
    An arrival-rate vector $\lambda\in[0,\infty)^{K}$ belongs to $\CAL S_{\nu,\gamma}$ if and only if
    \begin{align}\label{equation:farkas}
        \langle\lambda,w\rangle\le\sum_{m\in\CAL M}\nu(m)\max_{k\in\CAL K}\gamma(m,k)\,w(k)
    \end{align}
    holds for every $w\in[0,\infty)^{K}$.
\end{proposition}

Particular choices of $w$ will be made repeatedly below; see Remark~\ref{remark:load_form}.

\subsection{Dependence on the radial expectation}\label{remark:radial_expectation}
    An interesting fact follows from the cephoidal representation:
    $\CAL S_{\nu,\gamma}$ depends on the pair $(\nu,\gamma)$ through an object considerably coarser than the pair itself, obtained by recording only the directions in which the environments point and the total weight carried by each of these directions.

    The first step to see this is to forget the labelling of the environments.
    Write $\delta_z$ for the Dirac measure at $z$, and recall from Section~\ref{section:model_definition} that $\nu$ may be read either as a probability measure on $\CAL G$ or as a row vector indexed by $\CAL M$.
    The data $(\nu,\gamma)$ determine the probability measure on $[0,\infty)^{K}$
    \begin{align}\label{equation:theta_definition}
        \theta
        =\sum_{m\in\CAL M}\nu(m)\,\delta_{\gamma(m,\cdot)}
        =\sum_{g\in\CAL G}\nu(g)\,\delta_{g}.
    \end{align}
    Nothing is lost in the passage from $(\nu,\gamma)$ to $\theta$ except the labelling: the support of $\theta$ is $\CAL G$, and the mass it gives to $g\in\CAL G$ is $\nu(g)$.

    The second step is to decompose $\theta$ into a radial and an angular part.
    Fix an arbitrary norm $\|\cdot\|$ on $\BB R^{K}$ and write $\BB S_+=\cpare{x\in[0,\infty)^{K}:\|x\|=1}$ for the positive unit sphere.
    To each direction $x\in\BB S_+$, we associate the ray it spans,
    \begin{align}\label{equation:ray_definition}
        L_x=\cpare{cx:c\ge 0}.
    \end{align}
    The \emph{radial expectation} of $\theta$ is the function on $\BB S_+$ defined by
    \begin{align}\label{equation:radial_expectation_definition}
        A_\theta(x)
        =\int \|y\|\,\one\cpare{y\in L_x}\,\theta(\mathrm d y)
        =\sum_{g\in\CAL G\cap L_x}\nu(g)\,\|g\| ,
    \end{align}
    that is, the expected norm of a random environment with law $\theta$ on the event that it lies on the ray $L_x$ -- whence the name.
    It records, for each direction, the $\nu$-weighted total length of the environments pointing in that direction, and nothing more.
    Note that an environment equal to zero lies on every ray, but enters weighted by its norm and therefore contributes to no direction.

    The claim is that $\CAL S_{\nu,\gamma}$ depends on $\theta$ only through $A_\theta$: if $\theta'$ is the measure attached in the same way to another pair $(\nu',\gamma')$, on the same set of classes $\CAL K$ but possibly with a different number of environments, and $A_\theta=A_{\theta'}$, then $\CAL S_{\nu,\gamma}=\CAL S_{\nu',\gamma'}$.
    This rests on two properties of deGua simplices, both immediate from $\Gamma_v=\conv\cpare{0,v(1)e_1,\ldots,v(K)e_K}$:
    \begin{align}\label{equation:deGua_homogeneity}
        \Gamma_{cv}=c\,\Gamma_v
        \qquad\text{and}\qquad
        c_1\Gamma_v+c_2\Gamma_v=(c_1+c_2)\Gamma_v,
        \qquad c,c_1,c_2\ge 0 ,
    \end{align}
    the first by homogeneity of the convex hull, the second because $\Gamma_v$ is convex.
    In other words, a deGua simplex is determined by the direction of its generator up to a scalar factor, and simplices with collinear generators merge into a single one, the factors adding up.

    This suggests evaluating the cephoidal representation one ray at a time.
    An environment equal to zero contributes the simplex $\Gamma_0=\cpare{0}$, the neutral element for Minkowski sums, and may be set aside; each of the remaining ones lies on exactly one ray $L_x$ with $x\in\BB S_+$.
    Accordingly, fix $x\in\BB S_+$ and let $\CAL G_x$ be the set of non-zero environments lying on $L_x$.
    By the first identity in \eqref{equation:deGua_homogeneity}, each simplex $\Gamma_{\nu(g)g}$ with $g\in\CAL G_x$ is the multiple of $\Gamma_x$ by the factor $\nu(g)\|g\|$; by the second, the Minkowski sum of these simplices is the multiple of $\Gamma_x$ by the sum of the factors, which is precisely $A_\theta(x)$.
    That is, the environments lying on $L_x$ contribute the single addend
    \begin{align}
        \sum_{g\in\CAL G_x}\Gamma_{\nu(g)g}
        =\sum_{g\in\CAL G_x}\nu(g)\,\|g\|\,\Gamma_x
        =A_\theta(x)\,\Gamma_x,
    \end{align}
    all sums involving simplices being Minkowski sums.
    Since $\nu$ charges every environment (by irreducibility), $\CAL G_x$ is non-empty precisely when $A_\theta(x)>0$; summing the contributions over the rays therefore yields
    \begin{align}\label{equation:cephoid_radial_form}
        \CAL S_{\nu,\gamma}
        =\sum_{g\in\CAL G}\Gamma_{\nu(g)g}
        =\sum_{x\in\op{supp}(A_\theta)}A_\theta(x)\,\Gamma_x,
    \end{align}
    whose right-hand side involves $\theta$ only through $A_\theta$, as claimed.
    In particular, splitting an environment into two collinear ones whose weighted lengths add up to the original leaves the region unchanged.

    The ideas developed in this subsection seem to extend to environments with a continuous distribution, that is, when the law of $G_t$ is no longer carried by a finite set, and to provide tools for studying the stability region in that case.
    We see this as a promising research direction.

\section{Geometric implications of the cephoidal identification}

The cephoidal identification of the stability region in Theorem~\ref{theorem:cephoid_identification} allows us to inherit the machinery developed for cephoids, mainly by Rosenmüller and Pallaschke (see \parencite{cephoids}).
Two-dimensional cephoids admit a simple description, which we exploit in Proposition~\ref{proposition:2d-H-description} to characterise the stability region explicitly, for an arbitrary number of environments, by means of $M$ load inequalities, one per environment.
Such a description is convenient for the controller: it presents the region as the solution set of finitely many explicit linear inequalities, so that a given arrival-rate vector can be tested by direct substitution, rather than through the existence of a static policy supporting it, as in Theorem~\ref{theorem:shakkottai}.
Since the region scales linearly with the server capacity, the same inequalities moreover yield the smallest capacity with which a prescribed load can be served, so that the description answers a dimensioning question as well as a feasibility one.
It is, finally, constructive: as a corollary we obtain, in Proposition~\ref{proposition:2d_explicit_policy}, an explicit static policy supporting any given feasible arrival-rate vector.

Section~\ref{section:high-dimensional_case} turns to higher dimensions, where cephoids are considerably more involved.
There we present the description of a cephoid in terms of reference systems, certain Boolean matrices that encode its Pareto faces; when the generators are in general position, these can be determined by an iterative algorithm, but no closed-form description of the geometry is available.
As an immediate corollary, we obtain the minimal H-description of the region, one inequality per Pareto face, though -- we emphasise -- not explicit either.
Here the number of inequalities no longer matches the number of environments; remarkably, it is nevertheless given by an explicit combinatorial expression in $K$ and $M$.
Section~\ref{section:dimensioning} closes with the dimensioning application just mentioned, which draws on whichever of the two descriptions is available.

\subsection{Two-dimensional cephoids \texorpdfstring{($K=2$)}{(K=2)}}
\label{section:two-dimensional-case}

\begin{figure}[ht]
    \centering
    \includegraphics[width=0.9\textwidth]{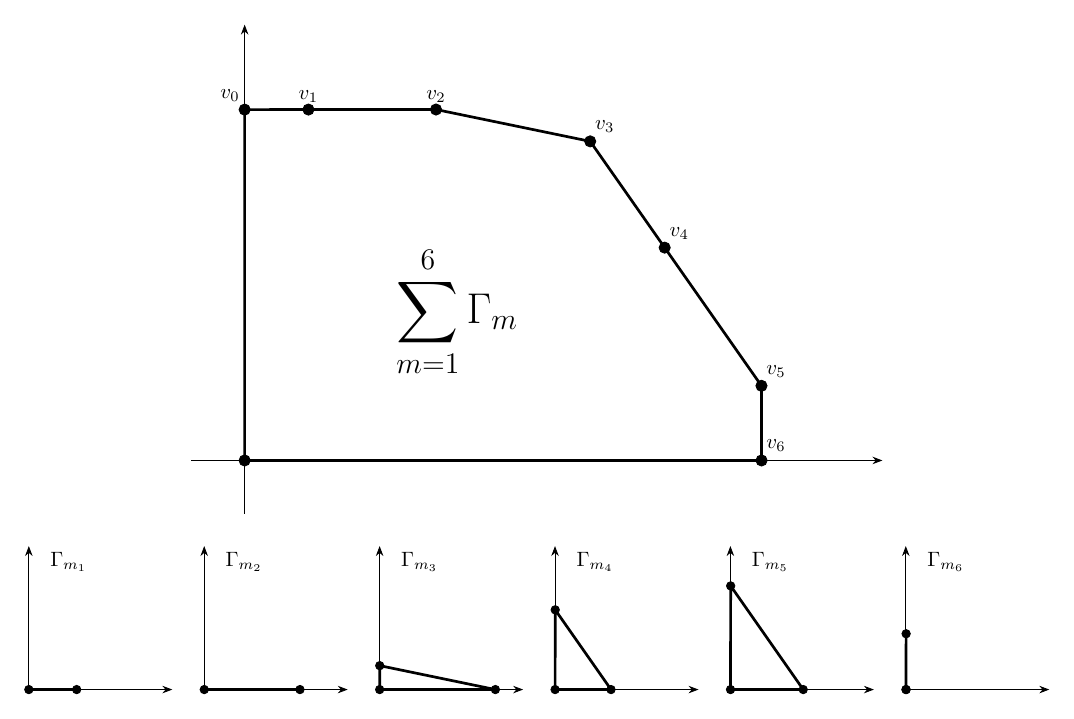}
    \caption{Two-dimensional cephoid formed from six deGua simplices.}
    \label{figure:2d_cephoid}
\end{figure}

In the two-dimensional case ($K=2$), a cephoid admits a simple description.
For completeness, we describe the procedure for summing finitely many two-dimensional deGua simplices $(\Gamma_{u_m})_{m\in\CAL M}$, referring the reader to \cite[Chapter~1]{cephoids} for further details.
The slope associated with $u\in[0,\infty)^2$ is defined as $-\frac{u(2)}{u(1)}\in[-\infty,0]$, with the convention $\frac{0}{0}=0$; it is the slope of the hypotenuse of $\Gamma_u$.
Relabelling the generators if necessary, we assume that $u_1,\ldots,u_M$ are ordered decreasingly in their slopes, that is, from the flattest hypotenuse to the steepest.
This costs no generality, and it is what makes the contour constructed below convex.
Define the points $v_0,v_1,\ldots,v_M$ by
\begin{align}
    &v_0(1)=0,\qquad v_0(2)=\sum_{m\in\CAL M}u_m(2),
    \\
    &v_m=v_{m-1}+(u_m(1),\,-u_m(2)),\quad m\ge 1.
\end{align}
Starting from $v_0$ on the vertical axis and proceeding rightwards, each generator contributes one edge, until $v_M$ is reached on the horizontal axis, so that the polygonal contour $v_0\mathrel{\text{---}}v_1\mathrel{\text{---}}\cdots\mathrel{\text{---}}v_M\mathrel{\text{---}}0\mathrel{\text{---}}v_0$ traces the boundary of the cephoid, the last two segments being the portions of the axes it contains.
Figure~\ref{figure:2d_cephoid} shows an example of a two-dimensional cephoid formed from six deGua simplices.

We now give an alternative description, which does not require the generators to be ordered by slope: the cephoid can also be described by $M$ inequalities, one per generator.
For $u\in[0,\infty)^2$, define its unit (outer) normal $n_u$ by
\begin{align}
    n_u=
    \begin{cases}
        \left|\left(\tfrac{1}{u(1)},\tfrac{1}{u(2)}\right)\right|^{-1}\left(\tfrac{1}{u(1)},\tfrac{1}{u(2)}\right)
        & \textnormal{if } u(1),u(2)>0, \\[4pt]
        e_2 & \textnormal{if } u(1)>0,\ u(2)=0, \\[2pt]
        e_1 & \textnormal{if } u(1)=0,\ u(2)>0, \\[2pt]
        0 & \textnormal{if } u=0,
    \end{cases}
\end{align}
where $|\cdot|$ is the Euclidean norm; only the direction of $n_u$ will matter, the inequalities below being homogeneous in it, so the normalisation is a matter of convenience.
With these definitions, $\sum_{m\in\CAL M}\Gamma_{u_m}$ consists precisely of the vectors $\lambda\in[0,\infty)^2$ satisfying, for every $m\in\CAL M$,
\begin{align}\label{equation:2d_inequalities_generic}
    \langle\lambda,n_{u_m}\rangle
    \le\sum_{m'\in\CAL M}\max\bigl\{u_{m'}(1)\,n_{u_m}(1),\ u_{m'}(2)\,n_{u_m}(2)\bigr\}.
\end{align}
Necessity is the case $w=n_{u_m}$ of the argument in Proposition~\ref{proposition:dual_description}, which applies verbatim to any cephoid; sufficiency follows from the contour above, since, once the generators are ordered by decreasing slope, the $m$-th inequality holds with equality on the segment $v_{m-1}\mathrel{\text{---}}v_m$, whose outward normal is $n_{u_m}$, so that the $M$ hyperplanes support the cephoid along its entire Pareto surface.
Two kinds of degeneracy may make one of these inequalities superfluous: the one indexed by a vanishing generator is vacuous, both sides reducing to zero, and two generators with the same slope yield the same inequality, so that one of the two is redundant.
If the generators are non-zero and their slopes pairwise distinct, none of the inequalities in \eqref{equation:2d_inequalities_generic} can be omitted.

We apply this to the stability region.
By Theorem~\ref{theorem:cephoid_identification}, $\CAL S_{\nu,\gamma}$ is the cephoid generated by the vectors $\nu(g)g$, $g\in\CAL G$; fixing any enumeration of $\CAL G$ puts these in the form $u_1,\ldots,u_M$ required above.
Since $n_u$ depends on $u$ only through its direction, we have $n_{\nu(g)g}=n_g$; and since each factor $\nu(g')$ multiplies both entries of $g'$, it may be pulled out of the corresponding maximum in \eqref{equation:2d_inequalities_generic}.
The enumeration then disappears from the statement, which we may write directly in terms of the environments:

\begin{proposition}[Explicit description in the case \texorpdfstring{$K=2$}{K=2}]\label{proposition:2d-H-description}
    In the case $K=2$, $\CAL S_{\nu,\gamma}$ consists precisely of the vectors $\lambda\in[0,\infty)^2$ satisfying
    \begin{align}
        \langle\lambda,n_{g}\rangle
        \le\sum_{g'\in\CAL G}\nu(g')\,
        \max\bigl\{g'(1)\,n_{g}(1),\ g'(2)\,n_{g}(2)\bigr\}
        \qquad\textnormal{for every } g\in\CAL G .
    \end{align}
\end{proposition}

\begin{remark}[Load form of the inequalities]\label{remark:load_form}
    Proposition~\ref{proposition:dual_description} describes $\CAL S_{\nu,\gamma}$ by a continuum of inequalities, one for each $w\in[0,\infty)^{K}$: every single one is necessary, and the whole family is sufficient.
    Among them, $M$ are singled out by the environments themselves.
    Suppose $\gamma>0$ and take, for $m\in\CAL M$, the weight vector $w_m(k)=\gamma(m,k)^{-1}$, $k\in\CAL K$.
    Substituting $w=w_m$ yields
    \begin{align}\label{equation:bounds_loads}
        \sum_{k \in \CAL{K}} \frac{\lambda(k)}{\gamma(m,k)}
        \leq \sum_{m' \in\CAL M} \nu(m') \max_{k \in \CAL{K}} \frac{\gamma(m',k)}{\gamma(m,k)},
        \qquad m \in \CAL M,
    \end{align}
    a per-environment load constraint, necessary for feasibility whatever the number of queues.

    For $K=2$ these $M$ inequalities are already sufficient.
    Indeed, when $\gamma(m,\cdot)$ has positive entries, the normal $n_{\gamma(m,\cdot)}$ is a positive multiple of $w_m$; and multiplying $w$ by a positive constant multiplies both sides of the inequality in Proposition~\ref{proposition:dual_description} by that same constant, so the inequality is unaffected.
    Substituting $w=w_m$ is therefore the same as substituting $w=n_{\gamma(m,\cdot)}$, and \eqref{equation:bounds_loads} coincides with the description given in Proposition~\ref{proposition:2d-H-description}; in this case it is thus not only necessary but also sufficient.

    This is a feature of the plane.
    Anticipating the next section, for general $K$ and generators in general position, the number of inequalities needed to describe the cephoid is $\binom{K+M-2}{K-1}$, which equals $M$ when $K=2$ but, as soon as $K>2$ and $M\ge 2$, exceeds it; one inequality per environment is then far from sufficient.
\end{remark}

We now show how to serve a given arrival-rate vector.
The idea behind the construction is economic.
Delivering service to class $2$ requires giving up service to class $1$, and the exchange rate in environment $m$ is $\gamma(m,1)/\gamma(m,2)$, the number of units of class-$1$ service forgone per unit of class-$2$ service obtained; note that the stationary mass $\nu(m)$ cancels from this ratio.
It is therefore optimal to buy the required class-$2$ service in the environments where it is cheapest, exhausting them in increasing order of the ratio until the demand $\lambda(2)$ is met, splitting the capacity in the single environment where the demand runs out, and devoting the whole capacity to class $1$ in the remaining, more expensive environments.
The resulting policy is a threshold rule, and the threshold is what the ordering \eqref{equation:ratio_ordering} locates.
Note that this ordering is the reverse of the one used for the contour above.

\begin{proposition}[Explicit static policy in the case \texorpdfstring{$K=2$}{K=2}]
\label{proposition:2d_explicit_policy}
    Assume $K=2$ and label the environments so that
    \begin{align}\label{equation:ratio_ordering}
        \frac{\gamma(1,1)}{\gamma(1,2)}\le\frac{\gamma(2,1)}{\gamma(2,2)}
        \le\cdots\le\frac{\gamma(M,1)}{\gamma(M,2)},
    \end{align}
    with the conventions $c/0=+\infty$ for $c>0$ and $0/0=0$, used here and in \eqref{equation:threshold_index}, and write
    \begin{align}
        R_0=0,\qquad R_m=\sum_{m'\le m}\nu(m')\,\gamma(m',2),\quad m\in\CAL M .
    \end{align}
    Let $\lambda\in\CAL S_{\nu,\gamma}$ and put
    \begin{align}\label{equation:threshold_index}
        m^{*}=\min\cpare{m\in\CAL M:R_m\ge\lambda(2)},
        \qquad
        \beta=\frac{\lambda(2)-R_{m^{*}-1}}{\nu(m^{*})\,\gamma(m^{*},2)} .
    \end{align}
    Let $\phi^{\lambda}$ be the matrix whose rows are
    \begin{align}\label{equation:2d_policy}
        \phi^{\lambda}(m,\cdot)=
        \begin{cases}
            (0,1) & \textnormal{if } m<m^{*},\\
            (1-\beta,\beta) & \textnormal{if } m=m^{*},\\
            (1,0) & \textnormal{if } m>m^{*}.
        \end{cases}
    \end{align}
    Then $m^{*}$ is well defined and $\beta\in[0,1]$, so that $\phi^{\lambda}$ is a static policy; moreover $\phi^{\lambda}$ supports $\lambda$, that is, $\lambda\le\nu\pare{\phi^{\lambda}\odot\gamma}$.
\end{proposition}

\begin{proof}
    We first check that \eqref{equation:threshold_index} makes sense.
    Since no policy delivers to class $2$ a mean rate exceeding $R_M$, we have $\lambda(2)\le R_M$, so that the set defining $m^{*}$ is non-empty.
    The minimality of $m^{*}$ then gives $R_{m^{*}-1}\le\lambda(2)\le R_{m^{*}}$, whence $\beta\in[0,1]$, the convention $0/0=0$ covering the case $R_{m^{*}-1}=R_{m^{*}}$ in which the denominator vanishes.
    Each row of $\phi^{\lambda}$ is therefore substochastic, and $\phi^{\lambda}$ is a static policy.

    By the definition of $\beta$,
    \begin{align}
        (\nu(\phi^\lambda\odot\gamma))(2)
        =R_{m^{*}-1}+\beta\,\nu(m^{*})\,\gamma(m^{*},2)
        =\lambda(2),
    \end{align}
    so it suffices to prove the inequality
    \begin{align}\label{equation:over_lambda_1}
        \lambda(1)\le F:=
        (\nu(\phi^\lambda\odot\gamma))(1)
        =\sum_{m>m^{*}}\nu(m)\,\gamma(m,1)+(1-\beta)\,\nu(m^{*})\,\gamma(m^{*},1).
    \end{align}

    If $\lambda(2)=0$, then $m^{*}=1$ and $\beta=0$, so $\phi^{\lambda}$ takes the value $(1,0)$ in every environment and $F=\sum_{m\in\CAL M}\nu(m)\gamma(m,1)$.
    This is the largest mean rate deliverable to class $1$, and $\lambda$ is feasible, so $\lambda(1)\le F$.

    Assume therefore $\lambda(2)>0$, and note that $\gamma(m^{*},2)>0$: otherwise $R_{m^{*}}=R_{m^{*}-1}$, which for $m^{*}=1$ gives $0\ge\lambda(2)$, and for $m^{*}\ge 2$ contradicts $R_{m^{*}-1}<\lambda(2)\le R_{m^{*}}$.
    Let
    \begin{align}
        w=\pare{\gamma(m^{*},2),\,\gamma(m^{*},1)}\in[0,\infty)^{2}.
    \end{align}
    Since $\lambda\in\CAL S_{\nu,\gamma}$, the inequality of Proposition~\ref{proposition:dual_description} applied to this $w$ reads
    \begin{align}\label{equation:farkas_at_w}
        \lambda(1)\,\gamma(m^{*},2)+\lambda(2)\,\gamma(m^{*},1)
        \le\sum_{m\in\CAL M}\nu(m)\max_{k\in\CAL K}\gamma(m,k)\,w(k),
    \end{align}
    and we shall show that the right-hand side equals $F\,\gamma(m^{*},2)+\lambda(2)\,\gamma(m^{*},1)$, which gives \eqref{equation:over_lambda_1} (since $\gamma(m^{*},2)>0$).

    We first evaluate the maximum.
    Its two arguments are $\gamma(m,1)\,\gamma(m^{*},2)$ and $\gamma(m,2)\,\gamma(m^{*},1)$, so comparing them amounts to comparing the ratios $\gamma(m,1)/\gamma(m,2)$ and $\gamma(m^{*},1)/\gamma(m^{*},2)$.
    By the ordering \eqref{equation:ratio_ordering}, the second argument dominates for $m\le m^{*}$ and the first for $m\ge m^{*}$.
    The environments with $\gamma(m,2)=0$ are covered as well: if $\gamma(m,1)>0$, the ratio is $+\infty$ and $m>m^{*}$, the first argument then being positive and the second zero; and if $\gamma(m,\cdot)=0$, the ratio is $0$ and both arguments vanish.
    Weighting by $\nu$ and summing,
    \begin{align}\label{equation:sum_at_w}
        \sum_{m\in\CAL M}\nu(m)\max_{k\in\CAL K}\gamma(m,k)\,w(k)
        =\gamma(m^{*},1)\,R_{m^{*}}
        +\gamma(m^{*},2)\sum_{m>m^{*}}\nu(m)\,\gamma(m,1),
    \end{align}
    the first term collecting the environments $m\le m^{*}$ by the definition of $R_{m^{*}}$.

    A direct computation now identifies the right-hand side of \eqref{equation:sum_at_w} with $F\,\gamma(m^{*},2)+\lambda(2)\,\gamma(m^{*},1)$: it suffices to replace $F$ by its expression in \eqref{equation:over_lambda_1} and $\lambda(2)$ by $R_{m^{*}-1}+\beta\,\nu(m^{*})\,\gamma(m^{*},2)$, whereupon the terms in $\beta$ cancel.
    Together with \eqref{equation:farkas_at_w}, this proves \eqref{equation:over_lambda_1}.
\end{proof}

\subsection{Higher-dimensional cephoids \texorpdfstring{($K\ge 3$)}{(K>=3)}}\label{section:high-dimensional_case}

This subsection is a brief review of the description of higher-dimensional cephoids developed mainly by Rosenmüller and Pallaschke, with no attempt at completeness.

\subsubsection*{Pareto surface and Pareto faces}

We begin by recalling two notions from convex geometry, for which we refer to \parencite{Schneider_2013}.
\begin{definition}
\label{definition:pareto_face}
    The \emph{Pareto surface} of a cephoid is the set of points $\lambda$ on its topological boundary such that, for every $\varepsilon>0$, the point $\lambda+(\varepsilon,\ldots,\varepsilon)$ does not belong to the cephoid.
    The \emph{Pareto faces} are the facets contained in the Pareto surface.
\end{definition}
In the two-dimensional case, the Pareto surface is the polyline $v_0 \mathrel{\text{---}} v_1 \mathrel{\text{---}} \cdots \mathrel{\text{---}} v_M$ constructed above, and the Pareto faces are its segments $v_{m-1}\mathrel{\text{---}}v_m$, $m\in\CAL M$.
The remaining facets of the cephoid are the two segments lying on the coordinate axes; they carry no information about the trade-off between the classes, which is why the Pareto faces are the objects of interest.

\subsubsection*{General position}

Throughout this subsection we assume that the generating vectors have positive entries and that the deGua simplices are in \emph{general position}, a condition introduced in \cite[Chapter~1, Definition~2.5]{cephoids} under the name of \emph{nondegeneracy}, where it is stated for families of positive vectors.
We do not reproduce the definition, which is somewhat technical; in substance, it rules out that two of the subsimplices spanned by the generators be scaled copies of one another.
For $K=2$, it simply prevents two of the deGua simplices from having the same slope, so that the $M$ segments of the Pareto surface are pairwise non-parallel.

The assumption is mild in our setting.
Positivity of the entries means that every class can be served, at some rate, in every environment; general position, for its part, is a genericity condition, satisfied by every gain matrix outside a set of Lebesgue measure zero, since its failure is confined to the zero set of finitely many non-trivial polynomials in the entries of $\gamma$.
The two do exclude structured models, and we return to one of them -- the ON/OFF case -- at the end of the subsection.

\begin{figure}[ht]
    \centering
    \includegraphics[width=0.6\linewidth]{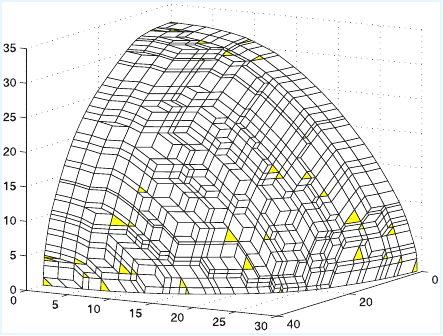}
    \caption{Three-dimensional cephoid formed from forty deGua simplices, using the MATLAB implementation, taken from \protect\parencite{Bourrieres2014}.}
    \label{figure:3d-cephoid}
\end{figure}

\paragraph{The case \texorpdfstring{$K=3$}{K=3}.}
This case was studied in \parencite{Bourrieres2014}, where explicit formulas for the number of Pareto faces were obtained, separated into triangles and parallelograms.
Analytical expressions were also derived there, allowing for a rapid implementation; the resulting output is shown in Figure~\ref{figure:3d-cephoid}.

\subsubsection*{Reference systems}

Let $u_1,\ldots,u_M\in[0,\infty)^{K}$ be the generators of the cephoid $\sum_{m\in\CAL M}\Gamma_{u_m}$, as in Definition~\ref{definition:cephoid}, and write $L$ for its number of Pareto faces $F_1,\ldots,F_L$; an explicit formula for $L$ is given at the end of this subsection.

By \cite[Chapter~3, Definition~1.1 and Theorem~1.2]{cephoids}, each Pareto face $F_l$ is determined by a \emph{reference system}: an $M$-tuple of index sets $(A^l_1,\ldots,A^l_M)$, one per deGua simplex, with $A^l_m\subseteq\CAL K$ for every $m\in\CAL M$.
We encode this $M$-tuple as a Boolean matrix $J_l\in\{0,1\}^{M\times K}$, setting $J_l(m,k)=\one\{k\in A^l_m\}$, and we call
\begin{align}
    \CAL J=\cpare{ J_l\in\{0,1\}^{M\times K}:l\in \{1,\ldots,L\} }
\end{align}
the \emph{set of reference systems} of $u_1,\ldots,u_M$.
It describes the Pareto surface $\bigcup_{l=1}^{L}F_l$ precisely, each face being recovered from its matrix by
\begin{align}\label{equation:face_from_reference_system}
    F_l=\sum_{m\in\CAL M}\conv\cpare{u_m(k)e_k:J_l(m,k)=1},
    \qquad l\in \{1,\ldots,L\}.
\end{align}
For each $m$, the term $\conv\cpare{u_m(k)e_k:J_l(m,k)=1}$ is a standard subsimplex of the $m$-th deGua simplex, and the $m$-th row of $J_l$ indicates which of its vertices $u_m(k)e_k$ -- equivalently, which coordinates $k$ -- span it.
A Pareto face is thus itself a Minkowski sum of subsimplices, one taken from each generator, and the reference system records exactly which.

It is instructive to see this in the two-dimensional case.
Assume, as before, that the generators are ordered decreasingly by slope.
Then $L=M$ and, by \cite[Chapter~5, Theorem~3.1]{cephoids},
\begin{align}
    J_l(m,\cdot)=
    \begin{cases}
        (1,0)&\textnormal{if }m<l,
        \\
        (1,1)&\textnormal{if }m=l,
        \\
        (0,1)&\textnormal{if }m>l.
    \end{cases}
\end{align}
In words, the $l$-th Pareto face is obtained by taking the full hypotenuse of the $l$-th deGua simplex and, from every other simplex, the single vertex on the first or the second axis according to whether that simplex precedes or follows the $l$-th one.
This is the segment $v_{l-1}\mathrel{\text{---}}v_l$ of the polyline, and the reference system is the combinatorial record of how it is assembled.

\subsubsection*{From reference systems to the H-description}

Once the reference systems are known, a description of the cephoid by linear inequalities follows readily.
For each $l$, the outward unit normal $n_l\in(0,\infty)^K$ to $F_l$ is obtained by solving the linear system requiring $\langle\cdot,n_l\rangle$ to be constant on each subsimplex $\conv\cpare{u_m(k)e_k:J_l(m,k)=1}$, $m\in\CAL M$.
For any point $p_l=\sum_{m\in\CAL M}p_{l,m}\in F_l$ with $p_{l,m}\in\conv\cpare{u_m(k)e_k:J_l(m,k)=1}$, the scalar $a_l=\langle p_l,n_l\rangle$ does not depend on the choice and, since $|n_l|=1$, equals the distance from the origin to the supporting hyperplane $\cpare{x:\langle x,n_l\rangle=a_l}$ of $F_l$.
Adding the $K$ trivial inequalities $\lambda(k)\ge 0$, which account for the facets lying in the coordinate hyperplanes, we obtain
\begin{align}\label{equation:H_description_cephoid}
    \sum_{m\in\CAL M}\Gamma_{u_m}
    =\cpare{ \lambda\in [0,\infty)^K:\langle\lambda,n_l\rangle\le a_l
    \ \textnormal{ for all } l\in\{1,\ldots,L\}}.
\end{align}

A description of the form \eqref{equation:H_description_cephoid} is what is called an \emph{H-description} of a polytope, as opposed to a description by vertices.
We stress that the two descriptions do not display the same information \emph{a priori}.
A reference system says how the corresponding Pareto face is assembled from the generators, and therefore exhibits at once its vertices -- as sums of the vertices $u_m(k)e_k$ of the subsimplices involved -- and the combinatorial structure of the Pareto surface: which faces meet, along what, and which generator contributes what to each.
The H-description retains only the supporting hyperplanes.
It determines the same polytope, so nothing is lost in principle; but neither the vertices nor the incidences among faces can be read off it -- recovering them amounts to a vertex enumeration -- and the link with the environments disappears altogether.
What the H-description does offer is immediate usability: the pairs $(n_l,a_l)$ are exactly what is needed to decide membership by direct substitution and, as Section~\ref{section:dimensioning} shows, to compute the least server capacity under which a prescribed arrival-rate vector can be served.

\begin{remark}[Minimality]\label{remark:minimal_H_description}
    An \emph{H-description} of a polytope $P$ is \emph{minimal} if no inequality can be removed without changing $P$; equivalently, if its inequalities are in one-to-one correspondence with the facets of $P$, each being satisfied with equality on the corresponding facet.
    For $P$ full-dimensional, a minimal H-description is unique up to positive scaling of the individual inequalities, and no description by fewer affine inequalities exists.

    The description \eqref{equation:H_description_cephoid} is minimal.
    Indeed, since the generators have positive entries, the cephoid is full-dimensional; each of the $L$ inequalities is tight precisely on the Pareto face $F_l$, and each of the $K$ trivial inequalities on a facet lying in a coordinate hyperplane, these $L+K$ facets being pairwise distinct.
    Moreover, by Remark~\ref{remark:cephoid_substochastic_vectors} the cephoid is closed under coordinatewise decrease within the non-negative orthant, which forces the outward normal of any facet either to have non-negative entries, in which case the facet lies on the Pareto surface, or to be of the form $-e_k$.
    Every facet is therefore of one of the two kinds above, and the cephoid has exactly $L+K$ of them, of which $L$ are Pareto faces.
\end{remark}

In \parencite{Halabian2014}, for a topology more general than ours, the stability region is described by linear inequalities, but the description is not minimal in general: some of the inequalities it involves may be dispensed with.

\subsubsection*{Iterative scheme}

\cite[Chapter~5, Theorems~3.1 and 3.7]{cephoids} provide an iterative procedure for constructing the set of reference systems of a cephoid; an explicit description of the Pareto faces in terms of the generating vectors appears to be absent from the literature.
Combining this procedure with \eqref{equation:H_description_cephoid}, and using the identification $u_m=\nu(m)\gamma(m,\cdot)$, we arrive at the following description of $\CAL S_{\nu,\gamma}$.

\begin{corollary}\label{corollary:description_msr_general}
    Let $u_m=\nu(m)\gamma(m,\cdot)$ for $m\in\CAL M$, and assume that $u_1,\ldots,u_M$ have positive entries and are in general position.
    Then
    \begin{align}\label{equation:H_description_msr}
        \CAL S_{\nu,\gamma}=\bigl\{\lambda\in[0,\infty)^K:\langle\lambda,n_l\rangle\le a_l\ \text{ for all }l\in\{1,\ldots,L\}\bigr\},
    \end{align}
    where the unit vectors $(n_l)_{l=1}^{L}$ and the strictly positive numbers $(a_l)_{l=1}^{L}$ are produced by the iterative procedure described above, applied to $u_1,\ldots,u_M$.
    This description is minimal in the sense of Remark~\ref{remark:minimal_H_description}.
\end{corollary}

The scope of the iterative scheme outside the general-position assumption is not clear to us; we have not investigated whether, or in what form, it extends to degenerate configurations.

\subsubsection*{The number of Pareto faces}

By \parencite{PR2010}, under the standing assumptions, the number of Pareto faces is given by the combinatorial expression
\begin{align}\label{equation:number_pareto_faces}
    L=\binom{K+M-2}{K-1}.
\end{align}
For $K=2$ this returns $L=M$, one Pareto face per environment, in accordance with the two-dimensional description obtained earlier.
Already for $K=3$ the count grows quadratically in the number of environments, $L=M(M+1)/2$, in agreement with \parencite{Bourrieres2014}: there are $M$ triangles, one for each generator contributing its full hypotenuse, and $\binom{M}{2}$ parallelograms, one for each pair of generators contributing an edge.

It is worth comparing this with the ON/OFF case.
There the number of environments is $M=2^{K}$, but one of them is the zero vector, whose deGua simplex is $\Gamma_0=\cpare{0}$ and which therefore contributes nothing to the Minkowski sum; the effective number of generators is then $2^{K}-1$.
Even with this count, \eqref{equation:number_pareto_faces} would predict $\binom{K+2^{K}-3}{K-1}$ Pareto faces, whereas the characterisation of Theorem~\ref{theorem:onoff-characterisation} consists of one inequality per subset of classes, of which the one indexed by the empty set is vacuous: $2^{K}-1$ informative inequalities, incomparably fewer as soon as $K\ge 3$.
There is no contradiction: the formula requires the generators to have positive entries and to be in general position, and the ON/OFF generators meet neither condition, those attached to a proper subset of classes having vanishing entries and the subsimplices they span being scaled copies of one another in great number.

\subsection{Dimensioning the capacity}
\label{section:dimensioning}

The server capacity was normalised to $1$ in Section~\ref{section:model_definition}.
We can now justify that this costs no generality and, in doing so, turn the descriptions obtained above into the answer to a design question.
Write $\CAL S^{(c)}_{\nu,\gamma}$ for the stability region of the system in which the server has capacity $c>0$, that is, in which the allocation vectors satisfy $\sum_{k\in\CAL K}\alpha(k)\le c$.
Granting a $c$-substochastic share of a gain is the same as granting a substochastic share of $c$ times that gain, so that $\CAL S^{(c)}_{\nu,\gamma}=\CAL S_{\nu,c\gamma}$.
Observe then that, from the first identity in \eqref{equation:deGua_homogeneity}, applied to each generator of the cephoid of Theorem~\ref{theorem:cephoid_identification}, we have
\begin{align}\label{equation:capacity_scaling}
    \CAL S^{(c)}_{\nu,\gamma}=c\,\CAL S_{\nu,\gamma}.
\end{align}

Consider now a prescribed arrival-rate vector $\lambda\neq 0$ and ask for the least capacity with which it can be served,
\begin{align}
    c^{*}(\lambda)=\min\cpare{c>0:\lambda\in\CAL S^{(c)}_{\nu,\gamma}}.
\end{align}
The set on the right-hand side is non-empty precisely when every class carrying a positive arrival rate can be served in some environment; the minimum is then attained, $\CAL S_{\nu,\gamma}$ being closed, and we set $c^{*}(\lambda)=+\infty$ otherwise.
By \eqref{equation:capacity_scaling}, the membership $\lambda\in\CAL S^{(c)}_{\nu,\gamma}$ amounts to $\lambda/c\in\CAL S_{\nu,\gamma}$, so that $c^{*}$ is the \emph{gauge} of the region $\CAL S_{\nu,\gamma}$: the factor by which the region must be dilated in order to contain a given point.
Under the assumptions of Corollary~\ref{corollary:description_msr_general}, substituting $\lambda/c$ for $\lambda$ in \eqref{equation:H_description_msr} and solving for $c$ gives
\begin{align}\label{equation:minimal_capacity}
    c^{*}(\lambda)=\max_{l\in\{1,\ldots,L\}}\frac{\langle\lambda,n_l\rangle}{a_l},
\end{align}
a maximum of $L$ ratios.
The Pareto face attaining the maximum in \eqref{equation:minimal_capacity} is the bottleneck of the system: the constraint that dictates the capacity required.
For $K=2$ the ratios are explicit in the parameters of the model, by Proposition~\ref{proposition:2d-H-description}, so that the dimensioning question is answered in closed form; for general $K$ they are produced by the iterative procedure, like the description itself.

\section{The ON/OFF case}

Recall the ON/OFF case introduced just before Remark~\ref{remark:hadamard_product}.
In this setting there is a fixed service-rate vector $r\in(0,\infty)^K$, and the environments are the vectors $r\odot b$ with $b\in\CAL B=\{0,1\}^{K}$.
Since $r$ has positive entries, the map $b\mapsto r\odot b$ is a bijection from $\CAL B$ onto $\CAL G$, so that we may and shall enumerate the environments by the patterns themselves: identifying $\CAL B$ with the power set $2^{\CAL K}$, we take $\CAL M=2^{\CAL K}$ as the index set of Section~\ref{section:model_definition}.
An index $m$ is thus at once a subset of $\CAL K$ -- the set of classes that are ON -- and the corresponding environment, whose gains are
\begin{align}\label{equation:gains_onoff}
    \gamma(m,k)=r(k)\,\one\{k\in m\},\quad k\in\CAL K.
\end{align}
Throughout the section we write $\rho(k)=\lambda(k)/r(k)$, $k\in\CAL K$, for the fraction of time that the server must devote to class $k$, while this class is ON, in order to keep up with its arrivals.

The ON/OFF case serves as a showcase for the whole paper: it is the one setting in which every description we have developed can be written down explicitly.
Theorem~\ref{theorem:onoff-characterisation} gathers them in a single statement, one condition per viewpoint: static policies, the cephoidal representation, the load inequalities of \parencite{tassiulas1993dynamic}, and the flow formulation.
Unlike in Theorem~\ref{theorem:GNF_characterisation}, the flow involved is \emph{classical} rather than generalised, which gives access to the max-flow/min-cut theorem and, through it, to a reading of the characterisation in terms of cuts.
Before stating the main result, we develop the necessary framework.

\begin{definition}[Network flow]
A \emph{(classical) network flow} is a generalised network flow, in the sense of Definition~\ref{definition:GNF}, in which all gains equal one, that is, with $\eta\equiv 1$.
\end{definition}

\begin{remark}
    It is common in the literature to define network flows with equalities, rather than inequalities, in the per-node constraints~\eqref{equation:flow_balance_GNF}.
    The two conventions are essentially equivalent; we work with inequalities in order to remain consistent with the works on generalised network flows on which we mainly rely.
    The passage from one convention to the other is made explicit in the proof of Theorem~\ref{theorem:onoff-characterisation}, at the point where the max-flow/min-cut theorem is invoked.
\end{remark}

We now define the particular network flow that serves our purposes.
\begin{definition}[\texorpdfstring{$\op{NF}_{\nu,r,\lambda}$}{NF (nu, r, lambda)}]\label{definition:NF_nu_r_lambda}
The network flow $\op{NF}_{\nu,r,\lambda}$ is defined as the one in Definition~\ref{definition:GNF_nu_gamma_lambda}, except that an environment $m$ is now joined only to the classes that are ON in $m$, and that no gains appear.
The precise definition is as follows:
\begin{align}
    &\CAL N=\{s\}\sqcup \CAL M\sqcup\CAL K\sqcup\{t\},
    \\
    &\CAL A=\{(s,m):m\in\CAL M\}\cup \{(m,k):m\in\CAL M,\ k\in m\}\cup\{(k,t):k\in \CAL K\}.
\end{align}
We deliberately write $k\in m$ instead of $\gamma(m,k)=r(k)$ to emphasise that, under the present enumeration, an environment $m$ is a subset of $\CAL K$.
The capacities are
\begin{align}
    &c(s,m)=\nu(m),\quad m\in\CAL M,
    \\
    &c(m,k)=+\infty,\quad (m,k)\in\CAL A,
    \\
    &c(k,t)=\rho(k),\quad k\in\CAL K.
\end{align}
\end{definition}

\begin{remark}
    The network flow just defined is essentially the specialisation to the ON/OFF case of the generalised network flow of Definition~\ref{definition:GNF_nu_gamma_lambda}; the two differences are only apparent.
    First, for $(m,k)\in\CAL M\times\CAL K$ with $k\notin m$, the arc gain $\eta(m,k)=\gamma(m,k)$ vanishes, which amounts to omitting the arc $(m,k)$ altogether.
    Second, by \eqref{equation:gains_onoff}, the gains satisfy $\gamma(m,k)=\gamma(m',k)\,(=r(k))$ whenever $k\in m\cap m'$; this common value depends only on $k$, and can therefore be absorbed into the capacities of the next layer of arcs, namely those entering the sink -- which is why the capacity of $(k,t)$ is $\rho(k)$ rather than $\lambda(k)$.
\end{remark}

We are now in a position to state our characterisation theorem.

\begin{theorem}[ON/OFF characterisation]\label{theorem:onoff-characterisation}
    Consider the ON/OFF case associated with a service-rate vector $r\in(0,\infty)^K$ and an arrival-rate vector $\lambda\in[0,\infty)^K$, and recall that $\rho(k)=\lambda(k)/r(k)$.
    The following conditions are equivalent:
    \begin{enumerate}
        \item\label{item:stabilisable} $\lambda$ is feasible.
        \item\label{item:shakkottai} There exists a static policy $\phi$ such that $\rho(k)\le\sum_{m\ni k}\nu(m)\phi(m,k)$ for every $k\in\CAL K$.
        \item\label{item:cephoid} $\lambda$ belongs to the cephoid $\sum_{m\in\CAL M}\Gamma_{\nu(m)\,\gamma(m,\cdot)}$.
        \item\label{item:tassiulas} $\sum_{k\in m}\rho(k)\le\nu\cpare{m'\in\CAL M:m'\cap m\neq\emptyset}$ for every $m\in\CAL M$.
        \item\label{item:network_flow} There exists an admissible flow for $\op{NF}_{\nu,r,\lambda}$ saturating the sink, that is, of value $\sum_{k\in\CAL K}\rho(k)$.
    \end{enumerate}
    In addition, as in Theorem~\ref{theorem:GNF_characterisation}, there is an explicit way of passing between static policies as in Item~\ref{item:shakkottai} and admissible flows for $\op{NF}_{\nu,r,\lambda}$ saturating the sink.
\end{theorem}

Item~\ref{item:tassiulas} can be rewritten as
\begin{align}\label{equation:tassiulas_complement}
    \sum_{k\in m}\rho(k)\le 1-\nu\cpare{\text{all classes in $m$ are OFF}},
    \quad m\in\CAL M,
\end{align}
in which form one recognises the characterisation obtained in \parencite{tassiulas1993dynamic}, there stated with strict inequalities and indexed by the non-empty subsets of $\CAL K$.
The theorem does not rest on that characterisation: the four equivalences established in its proof connect the five conditions without any appeal to \parencite{tassiulas1993dynamic}, so that Theorem~\ref{theorem:onoff-characterisation} yields these inequalities independently -- in a form in which they arise as the cuts of $\op{NF}_{\nu,r,\lambda}$.
These inequalities are not obtained from the machinery of Section~\ref{section:high-dimensional_case}, whose standing assumptions the ON/OFF generators violate; the comparison at the end of that subsection explains why the two counts differ so widely.

Item~\ref{item:network_flow} lets us inherit the tools of network flow theory for the study of the queueing problem; as in Section~\ref{section:generalised_network_flows}, feasibility can be decided and static policies constructed by strongly polynomial algorithms.
Here, moreover, the flow is classical, so one may appeal directly to the classical max-flow algorithms, which are simpler, rather than to the generalised-flow machinery invoked in Corollary~\ref{corollary:strongly_polynomial}.

\begin{proof}
Two of the equivalences are immediate.
Items~\ref{item:stabilisable} and \ref{item:shakkottai} are equivalent by Theorem~\ref{theorem:shakkottai} together with \eqref{equation:gains_onoff}, after dividing by $r(k)>0$.
Items~\ref{item:stabilisable} and \ref{item:cephoid} are equivalent by Theorem~\ref{theorem:cephoid_identification}.
The two remaining equivalences, between Items~\ref{item:shakkottai} and \ref{item:network_flow} and between Items~\ref{item:tassiulas} and \ref{item:network_flow}, are proved in the two steps below.
The first is very similar to the corresponding step in the proof of Theorem~\ref{theorem:GNF_characterisation}, and we include it for completeness.
Together, these four equivalences connect all five conditions, which are therefore equivalent.

\paragraph*{Items \ref{item:shakkottai} and \ref{item:network_flow}.}
Suppose that Item~\ref{item:network_flow} holds, that is, that there exists an admissible flow $f$ saturating the sink.
Since the value of $f$ equals $\sum_{k\in\CAL K}\rho(k)$ while $f(k,t)\le c(k,t)=\rho(k)$ for every $k$, we must have $f(k,t)=\rho(k)$ for every $k\in\CAL K$.
Define
\begin{align}\label{equation:def_phi_onoff}
    \phi(m,k)=
    \begin{cases}
        f(m,k)/\nu(m) & \text{if $k\in m$},
        \\
        0 & \text{otherwise},
    \end{cases}
    \qquad m\in\CAL M,\ k\in\CAL K,
\end{align}
the division being legitimate because $\nu(m)>0$ for every $m\in\CAL M$.
For every $m\in\CAL M$, the node-balance constraint at $m$ (outgoing flow at most incoming flow) and the capacity constraint at the arc $(s,m)$ give
\begin{align}
    \sum_{k\in\CAL K}\phi(m,k)=\frac{1}{\nu(m)}\sum_{k\in m}f(m,k)\le\frac{1}{\nu(m)}f(s,m)\le 1,
\end{align}
so $\phi$ is substochastic, and hence a static policy.
Moreover, the node-balance constraint at $k$ yields
\begin{align}
    \sum_{m\ni k}\nu(m)\phi(m,k)=\sum_{m\ni k}f(m,k)\ge f(k,t)=\rho(k),
\end{align}
which is precisely the inequality in Item~\ref{item:shakkottai}.

Conversely, suppose that Item~\ref{item:shakkottai} holds, with a static (in particular substochastic) policy $\phi$.
Define
\begin{equation}\label{equation:def_f_onoff}
\begin{aligned}
    &f(k,t)=\rho(k),\quad k\in \CAL K,
    \\
    &f(m,k)=\nu(m)\phi(m,k),\quad m\in\CAL M,\ k\in m,
    \\
    &f(s,m)=\sum_{k\in m}f(m,k),\quad m\in\CAL M.
\end{aligned}
\end{equation}
By construction, $f$ saturates the sink, and the node-balance constraints at the nodes $m\in\CAL M$ hold with equality.
The capacity constraints are also satisfied: indeed, $f(k,t)=\rho(k)=c(k,t)$, the arcs $(m,k)$ have infinite capacity, and the substochasticity of $\phi$ gives
\begin{align}
    f(s,m)=\nu(m)\sum_{k\in m}\phi(m,k)\le \nu(m)=c(s,m).
\end{align}
Finally, the node-balance constraint at each $k\in\CAL K$ holds because
\begin{align}
    \sum_{m\ni k}f(m,k)=\sum_{m\ni k}\nu(m)\phi(m,k)\ge \rho(k)=f(k,t),
\end{align}
the inequality being exactly Item~\ref{item:shakkottai}.
Hence $f$ is an admissible flow saturating the sink.

Equations~\eqref{equation:def_phi_onoff} and \eqref{equation:def_f_onoff} provide the stated explicit relation between static policies as in Item~\ref{item:shakkottai} and admissible flows saturating the sink.

\paragraph*{Items \ref{item:tassiulas} and \ref{item:network_flow}.}
For notational simplicity, set $V:=\sum_{k\in\CAL K}\rho(k)$, so that a flow saturates the sink exactly when its value equals $V$.
We shall prove that Item~\ref{item:network_flow} is equivalent to the condition that every $s$--$t$ cut has capacity at least $V$, and then identify this condition with Item~\ref{item:tassiulas}.

We first fix some notation.
For a flow $f$ and a node $n$, let
\begin{align}
    f_{\op{in}}(n)=\sum_{n':(n',n)\in\CAL A}f(n',n)
    \qquad\text{and}\qquad
    f_{\op{out}}(n)=\sum_{n':(n,n')\in\CAL A}f(n,n')
\end{align}
denote the flow entering and leaving $n$.
More generally, for sets of nodes $A,B\subseteq\CAL N$, we write $f(A\to B)=\sum_{a\in A,\,b\in B,\,(a,b)\in\CAL A}f(a,b)$ for the total flow on arcs from $A$ to $B$.

Our flows are defined with inequalities at the nodes, whereas the max-flow/min-cut theorem (Theorem~\ref{theorem:max_flow_min_cut} in Appendix~\ref{appendix:max_flow_min_cut}) concerns \emph{conservation flows}, those satisfying $f_{\op{in}}(n)=f_{\op{out}}(n)$ at every node $n\neq s,t$.
Two observations connect the two formulations.
First, every conservation flow is admissible in our sense, since the equalities $f_{\op{in}}(n)=f_{\op{out}}(n)$ imply the inequalities of Definition~\ref{definition:GNF}.
Second, the value of any admissible flow is bounded by the capacity of every $s$--$t$ cut $(S,T)$: since the sink has no outgoing arc, $|f|=f_{\op{in}}(t)$, and
\begin{align}
    |f|=f_{\op{in}}(t)\le\sum_{n\in T}\bigl(f_{\op{in}}(n)-f_{\op{out}}(n)\bigr)=f(S\to T)-f(T\to S)\le f(S\to T)\le c(S,T),
\end{align}
where the first inequality uses $f_{\op{in}}(n)\ge f_{\op{out}}(n)$ for $n\in T\setminus\{t\}$, and $c(S,T)$ denotes the capacity of the cut $(S,T)$ (Appendix~\ref{appendix:max_flow_min_cut}).
In particular, taking the cut $(\CAL N\setminus\{t\},\{t\})$, whose capacity is $\sum_{k\in\CAL K}c(k,t)=V$, no admissible flow has value greater than $V$.

These observations give the equivalence between Item~\ref{item:network_flow} and the condition that every $s$--$t$ cut has capacity at least $V$.
Indeed, if a flow saturating the sink exists, the cut bound yields $c(S,T)\ge V$ for every cut.
Conversely, if every cut has capacity at least $V$, then the minimum cut capacity is exactly $V$ -- being at most $V$ by the bound above -- so the max-flow/min-cut theorem, which applies even though some capacities are infinite since the minimum cut capacity is finite, provides a conservation flow of value $V$, which is admissible in our sense and saturates the sink.

It remains to show that this cut condition -- namely, that every $s$--$t$ cut has capacity at least $V$ -- is equivalent to Item~\ref{item:tassiulas}.
We do so by analysing the structure of minimum cuts, showing that it suffices to consider cuts of the form $T=\CAL A^{-}(X)\cup X\cup\{t\}$ with $X\subseteq\CAL K$, where $\CAL A^{-}(X)=\{n\in\CAL N:(n,x)\in\CAL A \text{ for some } x\in X\}$ (note that $\CAL A^{-}(X)\subseteq\CAL M$ whenever $X\subseteq\CAL K$).
Indeed, let $(S,T)$ be an $s$--$t$ cut and set $X=T\cap\CAL K$.
If $\CAL A^{-}(X)$ is not contained in $T$, then there exist $m\in\CAL A^{-}(X)\setminus T$ and $k\in X$ with $(m,k)\in\CAL A$; since this arc crosses the cut and has infinite capacity, such a cut has infinite capacity.
Hence any finite cut satisfies $\CAL A^{-}(X)\subseteq T$.
Figure~\ref{fig:network_on-off} depicts a general cut of finite capacity, whose capacity is
\begin{align}
    \sum_{m\in T\cap\CAL M}\nu(m)+\sum_{k\in\CAL K\setminus X}\rho(k),
\end{align}
the contribution of the highlighted arrows in the figure.
We may now conclude by observing that the cut defined by $\tilde T=\CAL A^{-}(X)\cup X\cup\{t\}$ has capacity
\begin{align}\label{equation:capacity_candidate_min_cut}
    \sum_{m\in \CAL A^{-}(X)}\nu(m)+\sum_{k\in\CAL K\setminus X}\rho(k),
\end{align}
which is no larger than $c(S,T)$, since $\CAL A^{-}(X)\subseteq T\cap\CAL M$.
Observe also that \eqref{equation:capacity_candidate_min_cut} is at least $V$ if and only if
\begin{align}\label{equation:inequality_tassiulas_with_X}
    \sum_{k\in X}\rho(k)
    \le
    \sum_{\substack{m\in\CAL M:\\ m\cap X\neq\emptyset}}\nu(m),
\end{align}
where we have used that $m\in\CAL A^{-}(X)$ if and only if $m\cap X\neq\emptyset$.
\begin{figure}[H]
    \centering
    \includegraphics[width=0.7\textwidth]{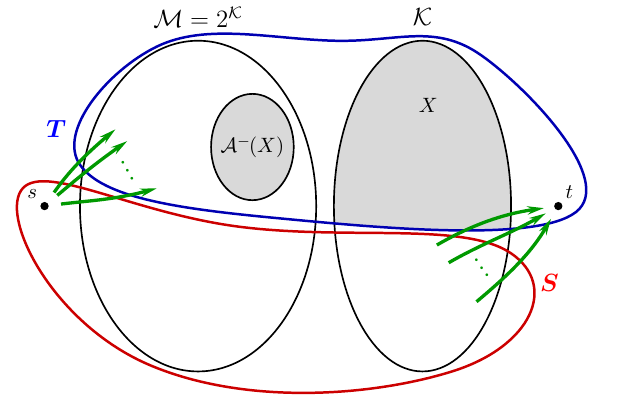}
    \caption{A general $s$--$t$ cut of finite capacity.}
    \label{fig:network_on-off}
\end{figure}
We have shown that every $s$--$t$ cut has capacity at least $V$ if and only if every $X\subseteq\CAL K$ satisfies \eqref{equation:inequality_tassiulas_with_X}.
This is precisely the desired equivalence, after relabelling $X$ as $m$ and the summation index $m$ as $m'$.
\end{proof}

\section{Conclusions}
This paper connects three areas: (i) queueing systems and operations research, (ii) combinatorial optimisation, and (iii) convex geometry.
The link between (i) and (ii) is provided by the identification with generalised network flows (Theorem~\ref{theorem:GNF_characterisation}) and, in the ON/OFF case, by the identification with classical network flows, whose cuts yield the explicit characterisation through the max-flow/min-cut theorem (Theorem~\ref{theorem:onoff-characterisation}).
The link between (i) and (iii) follows from the cephoidal representation (Theorem~\ref{theorem:cephoid_identification}).

Each identification suggests its own continuation.
The one with generalised network flows appears robust enough to accommodate more complex topologies -- for instance, several servers, or constraints coupling the classes.
The cephoidal identification, on the other hand, seems well suited to studying the stability region under continuous distributions of the environment, along the lines of Section~\ref{remark:radial_expectation}.
We leave both directions for future work.

\section*{Acknowledgements}

The authors acknowledge Matthieu Jonckheere for insightful discussions.

This research is partially supported by the French ``Agence Nationale de la Recherche (ANR)'' through the project ANR-22-CE25-0013-02 (ANR EPLER).

The authors used a large language model to assist with the literature search and review, to refine the wording and the organisation of the exposition, and to check and help repair arguments; every mathematical statement and proof was verified by the authors, who are solely responsible for the correctness of all results and references.

\appendix

\section{Proof of Theorem~\ref{theorem:shakkottai}}
\label{appendix:proof_characterisation}

Write
\begin{align}
    &\CAL C_{\op{st}}=\bigcup_{\phi\textnormal{ stochastic}}\cpare{\lambda\in[0,\infty)^K:\lambda\le\nu(\phi\odot\gamma)},
    \\
    &\CAL C_{\op{sub}}=\bigcup_{\phi\textnormal{ substochastic}}\cpare{\lambda\in[0,\infty)^K:\lambda\le\nu(\phi\odot\gamma)},
\end{align}
so that the statement to be proved reads $\overline{\MSR_{\nu,\gamma}}=\overline{\bigcup_{\phi\textnormal{ static}}\CAL R_\phi}=\CAL C_{\op{sub}}$.
We establish the four relations
\begin{align}
    \overline{\MSR_{\nu,\gamma}}
    \ \overset{\scriptscriptstyle (1)}{\supseteq}\ \overline{\bigcup_{\phi\textnormal{ static}}\CAL R_\phi}
    \ \overset{\scriptscriptstyle (2)}{\supseteq}\ \CAL C_{\op{st}}
    \ \overset{\scriptscriptstyle (3)}{=}\ \CAL C_{\op{sub}}
    \ \overset{\scriptscriptstyle (4)}{\supseteq}\ \overline{\MSR_{\nu,\gamma}},
\end{align}
which force all four sets to coincide.

\paragraph*{Proof of inclusion (1).}
Static policies are policies, so the union defining $\MSR_{\nu,\gamma}$ in \eqref{equation:MSR_definition} ranges over a larger family than the one on the right; the inclusion follows by monotonicity of the closure.

\paragraph*{Proof of inclusion (2).}
Let $\lambda\in\CAL C_{\op{st}}$ and pick a stochastic $\phi$ with $\lambda\le\nu(\phi\odot\gamma)$.
Since $\overline{\bigcup_{\phi\textnormal{ static}}\CAL R_\phi}$ is closed, it suffices to show that $\lambda^{\varepsilon}=(1-\varepsilon)\lambda$ belongs to $\CAL R_\phi$ for every $\varepsilon\in(0,1)$.
For every class $k$ with $\lambda(k)>0$, we have the strict inequality
\begin{align}\label{equation:strict_drift}
    \lambda^{\varepsilon}(k)<\sum_{m\in\CAL M}\nu(m)\,\phi(m,k)\,\gamma(m,k),
\end{align}
whereas a class with $\lambda(k)=0$ receives no arrivals and its queue does not grow.
Under the static policy $\phi$, the allocation depends on the environment alone, so the service offered to a given class does not depend on the lengths of the other queues.
For every $k$, the pair $((Q_t(k),G_t))_{t\in\BB N_0}$ is therefore a Markov chain in its own right: queue $k$ evolves as a single queue modulated by the environment, with mean arrival rate $\lambda^{\varepsilon}(k)$ and mean service rate given by the right-hand side of \eqref{equation:strict_drift}.
The strict inequalities \eqref{equation:strict_drift} thus make the drift negative in every coordinate carrying arrivals, the remaining queues receiving none, and the chain $((Q_t,G_t))_{t\in\BB N_0}$ is positive recurrent; this can be established, for instance, through the fluid-limit criterion of \parencite{SLAJV2025}, which applies to the joint process.
Letting $\varepsilon\to 0$ gives $\lambda\in\overline{\bigcup_{\phi\textnormal{ static}}\CAL R_\phi}$.

\paragraph*{Proof of equality (3).}
The inclusion $\CAL C_{\op{st}}\subseteq\CAL C_{\op{sub}}$ is immediate.
For the converse, any substochastic $\phi$ can be completed to a stochastic $\phi'\ge\phi$, and then $\nu(\phi'\odot\gamma)\ge\nu(\phi\odot\gamma)$, so that $\cpare{\lambda:\lambda\le\nu(\phi\odot\gamma)}\subseteq\cpare{\lambda:\lambda\le\nu(\phi'\odot\gamma)}$.

\paragraph*{Proof of inclusion (4).}
Since $\CAL C_{\op{sub}}$ is closed -- by Remark~\ref{remark:cephoid_substochastic_vectors} it is the cephoid $\sum_{m\in\CAL M}\Gamma_{\nu(m)\gamma(m,\cdot)}$, hence a polytope -- it is enough to prove $\CAL C_{\op{sub}}\supseteq\MSR_{\nu,\gamma}$.
Let $\lambda\in\MSR_{\nu,\gamma}$, so that there is a policy $\alpha$ under which the chain $((Q_t,G_t))_{t\in\BB N_0}$, with arrival-rate vector $\lambda$, is positive recurrent; let $\pi$ be its invariant distribution, a probability measure on $\CAL Q\times\CAL G$.
Define
\begin{align}\label{equation:phi_from_pi}
    \phi(g,k)=\frac{1}{\nu(g)}\sum_{q\in\CAL Q}\pi(q,g)\,\alpha_{q,g}(k),
    \qquad g\in\CAL G,\ k\in\CAL K.
\end{align}
The environment evolves autonomously, so the second marginal of $\pi$ is $\nu$; since each $\alpha_{q,g}$ is substochastic, it follows that
\begin{align}
    \sum_{k\in\CAL K}\phi(g,k)
    =\frac{1}{\nu(g)}\sum_{q\in\CAL Q}\pi(q,g)\sum_{k\in\CAL K}\alpha_{q,g}(k)
    \le\frac{1}{\nu(g)}\sum_{q\in\CAL Q}\pi(q,g)=1,
\end{align}
so that $\phi$ is substochastic.

It remains to prove that, for every $k\in\CAL K$,
\begin{align}\label{equation:bounds_per_queue}
    \lambda(k)\le\sum_{g\in\CAL G}\nu(g)\,\phi(g,k)\,g(k).
\end{align}
Consider the chain in its stationary regime and let $\tilde D_t(k)$ denote the effective departures from queue $k$ at time $t$, so that
\begin{align}\label{equation:increment_queue}
    Q_{t+1}(k)-Q_t(k)=A_t(k)-\tilde D_t(k).
\end{align}
This increment is integrable: $A_t(k)$ has mean $\lambda(k)$, and $\tilde D_t(k)$ never exceeds the intended departures, whose conditional mean in state $(q,g)$ is $\alpha_{q,g}(k)\,g(k)$, a quantity bounded uniformly because $\CAL G$ is finite.
Since $Q_{t+1}(k)$ and $Q_t(k)$ are identically distributed and the increment is integrable, we obtain, for every $t$,
\begin{align}\label{equation:stationary_balance}
    0=\BB E\spare{Q_{t+1}(k)-Q_t(k)}
    =\BB E\spare{A_t(k)}-\BB E\big[\tilde D_t(k)\big]
    =\lambda(k)-\BB E\big[\tilde D_t(k)\big].
\end{align}
The first equality does not require $Q_t(k)$ to be integrable, which positive recurrence by itself does not guarantee: applying the bounded map $x\mapsto\min(x,N)$ to both queue lengths gives $\BB E\spare{\min(Q_{t+1}(k),N)-\min(Q_t(k),N)}=0$ for every $N$, and, this map being $1$-Lipschitz, the integrand is bounded in absolute value by $\left|Q_{t+1}(k)-Q_t(k)\right|$, which is integrable; letting $N\to\infty$ yields the claim.
Conditioning on $(Q_t,G_t)$ and using again that the effective departures never exceed the intended ones, we obtain
\begin{align}
    \BB E\spare{\tilde D_t(k)}
    &=\sum_{q\in\CAL Q}\sum_{g\in\CAL G}\pi(q,g)\,
    \BB E\spare{\tilde D_t(k)\mid (Q_t,G_t)=(q,g)}
    \\
    &\le\sum_{q\in\CAL Q}\sum_{g\in\CAL G}\pi(q,g)\,\alpha_{q,g}(k)\,g(k)
    \\
    &=\sum_{g\in\CAL G}g(k)\sum_{q\in\CAL Q}\pi(q,g)\,\alpha_{q,g}(k)
    \\
    &=\sum_{g\in\CAL G}\nu(g)\,\phi(g,k)\,g(k),
\end{align}
the last equality being the definition \eqref{equation:phi_from_pi}.
Together with \eqref{equation:stationary_balance}, this gives \eqref{equation:bounds_per_queue}, which under the identification of $\CAL G$ with $\gamma$ reads $\lambda\le\nu(\phi\odot\gamma)$, and hence $\lambda\in\CAL C_{\op{sub}}$.

\section{Proof of Proposition~\ref{proposition:dual_description}}
\label{appendix:proof_dual_description}

By Theorem~\ref{theorem:shakkottai}, $\lambda\in\CAL S_{\nu,\gamma}$ if and only if the linear system \eqref{equation:feasibility_system} admits a solution.
Call the second group of constraints there, one for each environment, the \emph{capacity} constraints, and the third, one for each class, the \emph{demand} constraints.
By Farkas' lemma, \eqref{equation:feasibility_system} is infeasible if and only if there exist multipliers $z=\pare{z(m)}_{m\in\CAL M}$ for the capacity constraints and $w=\pare{w(k)}_{k\in\CAL K}$ for the demand constraints, both with non-negative entries, such that
\begin{align}\label{equation:farkas_certificate}
    z(m)\ge\nu(m)\,\gamma(m,k)\,w(k)\quad\text{for all }m\text{ and }k,
    \qquad\text{and}\qquad
    \sum_{m\in\CAL M}z(m)<\langle\lambda,w\rangle.
\end{align}
The multipliers $z$ can be eliminated.
Indeed, for a fixed $w$, the first condition in \eqref{equation:farkas_certificate} says precisely that $z(m)\ge\nu(m)\max_{k\in\CAL K}\gamma(m,k)w(k)$ for every $m$, whereas the second is most easily met by taking $z$ as small as the first permits; such a certificate therefore exists for a given $w$ if and only if $\langle\lambda,w\rangle>\sum_{m\in\CAL M}\nu(m)\max_{k\in\CAL K}\gamma(m,k)w(k)$.
Negating, $\lambda\in\CAL S_{\nu,\gamma}$ if and only if \eqref{equation:farkas} holds for every $w\in[0,\infty)^{K}$.
The necessity of \eqref{equation:farkas} was obtained independently, and without appeal to duality, in Section~\ref{section:cephoidal_representation}.

\section{\texorpdfstring{Adaptation of $\op{GNF}_{\nu,\gamma,\lambda}$}
        {Adaptation of GNF (nu, gamma, lambda)}}
\label{appendix:adaptation_GNF}

The strongly polynomial algorithms of \parencite{Vegh2017,olver2020} are stated for generalised flow networks with a designated sink $t$ but no source: every node other than $t$ is subject to the node-balance constraint, and flow can be created only along \emph{flow-generating cycles}, that is, cycles whose gains multiply to more than one.
The network $\op{GNF}_{\nu,\gamma,\lambda}$ associated with our problem includes a source $s$, exempt from that constraint, and is therefore not directly an instance of the model treated in those papers.
This appendix gives a simple equivalent reformulation that eliminates the source, allowing the cited algorithms to be applied verbatim -- once the arcs of vanishing gain or capacity have been removed, as explained in the proof of Corollary~\ref{corollary:strongly_polynomial}.

Denote by $(S_1)$ the system of capacity and node-balance constraints of $\op{GNF}_{\nu,\gamma,\lambda}$, in which $s$ and $t$ are exempt from the balance constraint.
We construct an auxiliary network by adding a new node $s'$ and the two arcs $(s,s')$ and $(s',s)$, both of capacity $1$ and with gains
\begin{align}
    \eta(s,s')=1,\qquad \eta(s',s)=2,
\end{align}
so that the cycle $s\to s'\to s$ is flow-generating.
Write $\CAL A':=\CAL A\cup\{(s,s'),(s',s)\}$ and let $(S_2)$ be the resulting system on $\CAL A'$, in which every node other than $t$ -- now including $s$ -- is subject to the node-balance constraint.
The system $(S_2)$ is thus in the standard form $(P_u)$ of \cite[Section~2]{Vegh2017}, treated there and in \parencite{olver2020}.

\begin{proposition}\label{proposition:adaptation_equivalence}
    The systems $(S_1)$ and $(S_2)$ are equivalent: the restriction to $\CAL A$ of a feasible solution of $(S_2)$ is feasible for $(S_1)$, and every feasible solution of $(S_1)$ extends to one of $(S_2)$.
    Moreover, the two networks have the same arcs entering $t$, so corresponding solutions have the same value; in particular the maximum values coincide, and a maximum flow for $(S_2)$ restricts to a maximum flow for $(S_1)$.
\end{proposition}
\begin{proof}
\emph{From $(S_2)$ to $(S_1)$.} Let $f'\colon\CAL A'\to[0,\infty)$ be feasible for $(S_2)$.
Every constraint of $(S_1)$ is also a constraint of $(S_2)$, and the arcs $(s,s')$ and $(s',s)$ appear in no constraint of $(S_1)$.
Hence the restriction $f'|_{\CAL A}$ is feasible for $(S_1)$.

\emph{From $(S_1)$ to $(S_2)$.} Conversely, let $f\colon\CAL A\to[0,\infty)$ be feasible for $(S_1)$.
Set
\begin{align}
    F:=\sum_{m\in\CAL M}f(s,m)
\end{align}
and define $f'\colon\CAL A'\to[0,\infty)$ by
\begin{align}
    f'|_{\CAL A}:=f,\qquad f'(s,s'):=F,\qquad f'(s',s):=F .
\end{align}
The constraints of $(S_2)$ that are not constraints of $(S_1)$ are the following three, and all of them hold:
\begin{enumerate}
    \item[(i)] the capacity constraints on $(s,s')$ and $(s',s)$, which hold because the capacity constraints of $(S_1)$ at the arcs leaving $s$ give $F\le\sum_{m\in\CAL M}\nu(m)=1$;
    \item[(ii)] the node-balance constraint at $s'$, namely $\eta(s,s')\,f'(s,s')\ge f'(s',s)$, which reads $F\ge F$;
    \item[(iii)] the node-balance constraint at $s$, namely $\eta(s',s)\,f'(s',s)\ge f'(s,s')+\sum_{m\in\CAL M}f'(s,m)$, which reads $2F\ge F+F$.
\end{enumerate}
Hence $f'$ is feasible for $(S_2)$.
\end{proof}

\section{Max-flow/min-cut theorem}\label{appendix:max_flow_min_cut}
In this appendix we recall the max-flow/min-cut theorem, referring to the classical monograph \parencite{ford1962flows} for details.
We consider a classical network flow, that is, a generalised network flow $(\CAL N,\CAL A,s,t,c,\eta)$ in the sense of Definition~\ref{definition:GNF} with $\eta\equiv 1$.
Since the gain function plays no role, we omit it and simply write $(\CAL N,\CAL A,s,t,c)$.
Capacities are allowed to take the value $+\infty$.
An \emph{$s$--$t$ cut} is a partition $(S,T)$ of the node set $\CAL N$ with $s\in S$ and $t\in T$.
Its \emph{capacity} is the total capacity of the arcs crossing from $S$ to $T$,
\begin{align}
    c(S,T)=\sum_{\substack{(a,b)\in\CAL A:\\ a\in S,\ b\in T}}c(a,b).
\end{align}
The theory is developed under \emph{flow conservation}: one requires the incoming and outgoing flow to be equal -- rather than the mere inequality of Definition~\ref{definition:GNF} -- at every node $n\in\CAL N\setminus\{s,t\}$.
Recall that the value of a flow $f$ is $|f|=\sum_{n:(n,t)\in\CAL A}f(n,t)$.
\begin{theorem}[Max-flow/min-cut theorem]\label{theorem:max_flow_min_cut}
    The supremum of the values of the conservation flows equals the minimum capacity of an $s$--$t$ cut, the minimum being attained.
    If this common value is finite, the supremum is attained as well.
\end{theorem}

\printbibliography

\end{document}